\documentclass{article}

\usepackage[utf8]{inputenc}
\usepackage[T1]{fontenc}

\usepackage{amsmath, amssymb, amsthm}
\usepackage{float}
\usepackage{graphicx}
\usepackage{hyperref}
\usepackage{xcolor}
\usepackage{bm}
\usepackage{subcaption}
\usepackage[margin=1in]{geometry}
\usepackage{tikz}
\usepackage{tikz-cd}
\usepackage[normalem]{ulem}
\usepackage{mathtools}

\theoremstyle{definition}
\newtheorem{theorem}{Theorem}[section]
\newtheorem*{theorem*}{Theorem}
\newtheorem*{maintheorem*}{Main Theorem}

\newtheorem{lemma}[theorem]{Lemma}

\newtheorem{corollary}[theorem]{Corollary}

\newtheorem{proposition}[theorem]{Proposition}

\newtheorem{example}[theorem]{Example}
\newtheorem{remark}[theorem]{Remark}
\newtheorem{definition}[theorem]{Definition}
\newtheorem{convention}[theorem]{Convention}

\newcommand{\R}{\mathbb{R}}
\newcommand{\U}{U}
\newcommand{\LL}{L}
\newcommand{\N}{N}
\newcommand{\M}{M}
\newcommand{\C}{C}
\newcommand{\V}{V}

\newcommand{\1}{\mathbb{1}}
\newcommand{\W}{W}
\newcommand{\K}{K}
\newcommand{\RR}{\mathcal{R}}
\newcommand{\PP}{\mathcal{P}}

\newcommand{\id}{\mathrm{id}}
\newcommand{\Id}{\mathrm{Id}}
\newcommand{\Del}{\Delta}
\newcommand{\len}{\ell}
\newcommand{\dI}{\hat{d}^{\RR}}

\newcommand{\e}{\varepsilon}
\newcommand{\transition}[2]{\varphi^{#2}_{#1}}

\newcommand{\vect}{\mathbf{vect}}
\newcommand{\Rnmod}{\mathbb{R}^n\textbf{-mod}}
\newcommand{\vOne}{\textbf{1}}
\newcommand{\vZero}{\textbf{0}}
\newcommand{\norm}[1]{\left\lVert#1\right\rVert}

\newcommand{\im}{\mathrm{im}}

\newcommand{\ba}{\bm{a}}
\newcommand{\bb}{\bm{b}}
\newcommand{\bc}{\bm{c}}
\newcommand{\bd}{\bm{d}}
\newcommand{\bx}{\bm{x}}
\newcommand{\by}{\bm{y}}
\newcommand{\bp}{\bm{p}}
\newcommand{\br}{\bm{r}}
\newcommand{\bz}{\bm{z}}
\newcommand{\bq}{\bm{q}}
\newcommand{\x}[1]{x_{#1}}

\definecolor{myRed}{RGB}{230,30,40}
\definecolor{myPurple}{RGB}{177,127,199}

\title{Intrinsic Interleaving Distance on the Space of Rectangle-Decomposable Persistence Modules}

\author{Mujtaba Ali, Tom Needham}

\begin{document}

\maketitle
\begin{abstract}
    The isometry theorem of Chazal et al.~and Lesnick is foundational to the theory of classical persistent homology. It says that the map taking a persistence module to its barcode decomposition is an isometry with respect to interleaving and bottleneck distances. There is no exact analogue of this result for multiparameter persistent homology, due to the lack of interval decompositions in general. Bjerkevik studied a natural extension, which restricts attention to the setting of modules which are assumed to admit a decomposition as a direct sum of characteristic modules supported on rectangles, and showed that the barcode map is Lipschitz with a dimension-dependent constant, and gave a two-parameter example in which the two distances differ. In this paper, we prove an alternative generalization of the isometry theorem: on the space of rectangle-decomposable modules, the barcode map is an isometry with respect to the \emph{intrinsic metric} associated to interleaving distance and the bottleneck distance. Consequences include the fact that the interleaving distance is not a length metric on this space when the number of parameters is at least two, and a new stability result for bottleneck distance. As byproducts of our proof strategy, we give an explicit multiparameter version of the classical Interpolation Lemma, we show that the interleaving distance does not admit an upper Alexandrov curvature bound, and we prove that the bottleneck and Hausdorff distances agree in a neighborhood of each rectangle-decomposable module.
\end{abstract}

\section{Introduction}

The isometry theorem of Chazal et al.~\cite{chazal2009proximity} and Lesnick~\cite{lesnick2015theory} is a foundational result in the theory of persistent homology. It provides a direct link between the \emph{bottleneck distance}, an optimization-based metric on the space of persistence diagrams~\cite{landi1997new,cohen2007stability}, and the \emph{interleaving distance}, a category-theoretic metric on the space of one-parameter persistence modules~\cite{chazal2009proximity}: namely, the map taking a pointwise finite-dimensional persistence module to its persistence diagram via its barcode decomposition (see~\cite{crawleyboevey2015decomposition}) is an isometry with respect to these distances. The fact that this map is an isometry is non-trivial, due to the apparently quite different definitions of the two involved metrics, while also being practically useful, as it links the computationally tractable bottleneck distance to the elegant and theoretically convenient interleaving distance. For example, the classical bottleneck stability theorem for sublevel persistent homology was initially shown via a somewhat complicated combinatorial proof~\cite{cohen2007stability}, but it follows quite directly when using the interleaving distance formalism~\cite[Theorem~5.3]{lesnick2015theory}.

The definition of interleaving distance easily extends to the setting of multiparameter persistence modules~\cite{lesnick2015theory}. It is natural to ask whether the isometry theorem also extends to this setting. An immediate hurdle arises in that multiparameter modules do not admit interval decompositions, in general~\cite[Section~4.1]{botnanlesnick}. As a result, special attention has been paid to specialized classes of modules which do have interval decompositions, frequently with the additional assumption that the intervals in the barcode have convenient geometric structure~\cite{bakke2021stability,ali2026hausdorff}, in which case a direct analogue of bottleneck distance can be defined. In particular, in~\cite{bakke2021stability}, Bjerkevik works in the setting of \emph{rectangle-decomposable modules}, that is, persistence modules over $\R^n$ which are decomposable as direct sums of characteristic modules over \emph{rectangles} in $\R^n$; this is a natural generalization of the one-parameter setting, where a rectangle is just an interval. In this setting, it is shown that the map taking a module to its decomposition is Lipschitz with respect to interleaving and bottleneck distances, with Lipschitz constant $2n-1$. It is shown by example that this constant is sharp for $n=2$~\cite[Example~5.2]{bakke2021stability}, and this example can be extended to arbitrary dimension to show that the associated candidate for a generalization of the isometry theorem fails for $n > 1$. 

\smallskip
\noindent {\bf Overview of Main Results.} In this paper, we show that an alternative generalization of the isometry theorem does, in fact, hold. We state our main result somewhat informally below. To keep the statement concise, we introduce some notation, with pointers to precise definitions later in the article. Let $\mathcal{R}$ denote the space of finite direct sums of the $\R^n$-rectangle modules considered here (Section~\ref{sec:rectangle-modules}), let $d_I^\mathcal{R}$ denote the restriction of interleaving distance to this space (Definition~\ref{def:interleaving-distance}), and let $d_B^\mathcal{R}$ denote the bottleneck distance on this space (Definition~\ref{def:bottleneck dist}). Finally, let $\hat{d}_I^\mathcal{R}$ denote the intrinsic (length) metric associated to $d_I^\mathcal{R}$ (Definition~\ref{def:intrinsic-interleaving}).

\begin{maintheorem*}[Theorem \ref{theorem: dI^=db}]
The map taking a rectangle-decomposable $\R^n$-module to its decomposition is an isometry of the extended pseudometrics  $\hat{d}_I^\mathcal{R}$ and $d_B^\mathcal{R}$.
\end{maintheorem*}

When $n=1$, this recovers the classical isometry theorem on the class of finite barcodes considered here, and the interleaving distance equals its associated intrinsic metric on that class. Our higher-dimensional generalization of the isometry theorem has some interesting direct consequences:
\begin{itemize}
    \item Combining the main theorem with the aforementioned work of Bjerkevik, we deduce in Corollary \ref{cor:interleaving_not_intrinsic} that the restricted interleaving distance $d_I^\mathcal{R}$ is not intrinsic when $n\geq2$.
    \item Theorem \ref{thm: stability} gives a novel bottleneck stability result for sublevel set persistent homology of certain classes of $\R^n$-valued filtration functions.
\end{itemize}

While developing the proof of the main theorem, we proved some auxiliary results. Although some of them are not directly relevant to the main theorem, we believe that they are potentially of interest to the community:

\begin{itemize}
    \item {\emergencystretch=1em In Proposition~\ref{prop: interpolation}, we extend the Interpolation Lemma from one-parameter persistence theory~\cite[Lemmas~4.6 and~4.7]{chazal2009proximity} to the multiparameter setting. We note that Vipond constructed geodesics between finitely presented multiparameter modules in~\cite[Corollary~3.5.5]{review-vipond2021}. Here we give a pointwise construction from a specified interleaving of pointwise finite-dimensional modules. Moreover, the multiparameter version gives some insight into the differences in the theory for $n=1$ and $n>1$. Our goal was to use this lemma in the proof of the main theorem, but our plan failed because we discovered that interpolations between rectangle-decomposable modules need not stay rectangle-decomposable when $n > 1$ (see Example~\ref{ex:nonrectangle-interpolation}).\par} 
    \item Proposition~\ref{prop: rect decom interpolation} provides an alternative version of the Interpolation Lemma for the restriction of interleaving distance to the space of rectangle modules (i.e., rectangle-decomposable modules whose decompositions consist of a single summand). Together with our general interpolation result, this is used in Proposition \ref{prop:non-local-CAT} to show that the metric quotient of the finite-distance component of zero has no local upper Alexandrov curvature bound for $n\geq2$. Proposition~\ref{prop: rect decom interpolation} is also applied to show that bottleneck distance is intrinsic on the space of rectangle-decomposable modules, which is in turn used in the proof of the main theorem.
    \item The proof of the main theorem uses Proposition \ref{prop:local-db-dh}, which establishes equality of bottleneck and Hausdorff distances from a fixed rectangle-decomposable module to all sufficiently close modules in this class. In the one-parameter setting, the corresponding local matching argument appears in the proof of the Easy Bijection Lemma of~\cite{cohen2007stability}; see also~\cite[Section~4.3.2]{chazal2009proximity}, but we were not able to find a proof in the literature for the multiparameter setting. 
\end{itemize}

 Intrinsic metrics have been studied in several settings within topological data analysis. For finite persistence diagrams, Ayhan and Needham~\cite{ayhan_needham2027} show that the intrinsic erosion metric coincides with the bottleneck distance. For finitely presented multiparameter modules, Vipond~\cite[Theorem~3.5.6]{review-vipond2021} compares the intrinsic matching distance on fibered barcodes, using interleaving-continuous paths, with the interleaving distance. Related results appear in the study of Reeb graphs and merge trees: Carri\`ere and Oudot~\cite{carriere_oudot2017} show that the intrinsic bottleneck and intrinsic functional distortion metrics on Reeb graphs are equivalent up to constant factors, while Beers and Grindstaff~\cite[Theorem~21]{beers_grindstaff2025} show that the intrinsic bottleneck metric on merge trees equals the interleaving distance.  A similar relationship holds in our setting, where the intrinsic interleaving metric on rectangle-decomposable multiparameter persistence modules coincides with the bottleneck distance.

\smallskip
\noindent {\bf Outline of the Paper.} The paper is organized as follows. Section \ref{sec:background} introduces the basic definitions and preliminary results concerning persistence modules, with particular emphasis on interval-decomposable and rectangle-decomposable modules, as well as various notions of distance on spaces of persistence modules, including the interleaving, bottleneck, and Hausdorff distances. In Section \ref{sec:interpolation}, we study interpolation of general persistence modules and construct interpolations that preserve rectangle decomposability. We also investigate geodesics in the metric quotient of the finite-distance component of zero in the ambient space of $\R^n$-modules, for $n\geq2$, and show that this space is not locally $\mathrm{CAT}(\kappa)$ for any finite $\kappa$. Finally, in Section~\ref{sec:intrinsic_interleaving}, we establish our main result and derive bottleneck stability results in certain special cases.

\section{Background}\label{sec:background}

In this section, we review the background material necessary to understand the main results. Detailed expositions can be found in~\cite{burago2001course, lesnick2015theory, dey2018computing, edelsbrunner2010computational, bubenik2015metrics}.

\subsection{Persistence Modules}

Let $(\PP,\leq)$ be a partially ordered set. View $\PP$ as a category whose objects are the elements of $\PP$, with a unique morphism $a\to b$ whenever $a\leq b$, and no morphism otherwise. Let $\vect_K$ denote the category of finite-dimensional vector spaces over a field $K$. 

\begin{definition}[Persistence module]\label{def:P_Modules}
A \emph{persistence module} $U$ over $\PP$ is a functor $U: \PP \to \vect_K$. Explicitly, for every $p\in \PP$, there is a finite-dimensional vector space $U(p)$, and for every $p\leq q$, there is a linear map
\(
\transition{(p,q)}{U}: U(p) \to U(q).
\)
These maps satisfy
\(
\transition{(q,r)}{U}\circ \transition{(p,q)}{U}
=
\transition{(p,r)}{U}
\)
for every $p\leq q\leq r$, and
\(
\transition{(p,p)}{U}=\id
\)
for every $p\in \PP$. A \emph{morphism} between two persistence modules $U$ and $V$ over $\PP$ is a natural transformation from $U$ to $V$.
\end{definition}

\begin{definition}[Interval in a poset]
A subset $I\subseteq \PP$ is called an \emph{interval} if it satisfies the following two conditions:
\begin{enumerate}
    \item $I$ is \emph{poset-convex}, i.e., for any $p,q\in I$ with $p\leq q$, every $r\in \PP$ satisfying $p\leq r\leq q$ also lies in $I$;
    
    \item $I$ is \emph{poset-connected}, i.e., for any $p,q\in I$, there exists a finite zigzag in $I$ connecting $p$ and $q$. That is, there exist $p=r_0,r_1,\ldots,r_m=q$ in $I$ such that each consecutive pair is comparable.
\end{enumerate}
\end{definition}

We next associate a persistence module to each interval $I\subseteq\PP$. These modules will serve as the basic building blocks for the decompositions considered in this paper.

\begin{definition}[Characteristic module]
Let $I$ be an interval in $\PP$. The \emph{characteristic module} over $\PP$ of $I$, $C^{I}:\PP\to\vect_{K}$, is defined by
\[
C^{I}(p) \coloneqq 
\begin{cases}
K, & \text{if } p\in I, \\
0, & \text{otherwise,}
\end{cases}
\qquad \text{and} \qquad
\transition{(p,q)}{C^{I}} \coloneqq
\begin{cases}
\id, & \text{if } p,q\in I, \\
0, & \text{otherwise.}
\end{cases}
\]
Here, $0$ denotes the zero vector space and the zero linear map, as appropriate, and $\id$ denotes the identity map on $K$. 

A persistence module $U:\PP\to\vect_{K}$ is called an \emph{interval module} if \( U=C^{I} \) for some interval $I\subseteq\PP$. In this case, we call $I$ the \emph{support} of $U$. When $I=\emptyset$, the corresponding characteristic module $C^{I}$ is the zero persistence module, denoted by $\vZero$.
\end{definition}

\begin{definition}[Interval-decomposable module]
A persistence module $U:\PP\longrightarrow \vect_K$ is called \emph{interval-decomposable} if there exists a finite multiset \(B(U)\) of nonempty intervals in \(\PP\) such that
\[
U\cong \bigoplus_{I\in B(U)} C^I.
\]
The multiset \(B(U)\) is called the \emph{barcode} of \(U\). 
\end{definition}

\begin{convention}
    Throughout the rest of the paper, whenever we assume interval decomposability, we require the barcode to be finite. 
\end{convention}

Under the hypotheses of the Azumaya--Krull--Remak--Schmidt decomposition theorem, the barcode \(B(U)\) is uniquely determined by \(U\), up to permutation of the interval summands~\cite{azumaya1950corrections}.

\begin{definition}[Components of a morphism]
\label{def:components-morphism}
Let $U$ and $V$ be interval-decomposable persistence modules over $\PP$, with fixed decompositions
\[
U\cong\bigoplus_{I\in B(U)} C^I,
\qquad
V\cong\bigoplus_{J\in B(V)} C^J.
\]
For each $I\in B(U)$ and $J\in B(V)$, let $\iota_I^U:C^I\rightarrow U$ and $\pi_J^V:V\rightarrow C^J$ be the corresponding inclusion and projection maps, respectively. Given a morphism $f:U\longrightarrow V$, its
\emph{$(I,J)$-component} is the morphism
\[
f_{I,J}
:=
\pi_J^V\circ f\circ\iota_I^U
:
C^I\longrightarrow C^J.
\]

\end{definition}

\begin{remark}\label{rem:component-calculus}
With the notation of Definition~\ref{def:components-morphism},
a morphism is uniquely determined by its components.
More precisely,
\[
f
=
\sum_{\substack{I\in B(U)\\ J\in B(V)}}
\iota_J^V\circ f_{I,J}\circ\pi_I^U.
\]

The component description is also compatible with
composition. Let $f:U\longrightarrow V$ and $g:V\longrightarrow W$ be morphisms between interval-decomposable modules, with fixed decompositions of $U$, $V$, and $W$. Then, for
$I\in B(U)$ and $L\in B(W)$,
\begin{equation}\label{eqn:composition morphism}
(g\circ f)_{I,L}
=
\sum_{J\in B(V)}
g_{J,L}\circ f_{I,J}.
\end{equation}
\end{remark}

\subsection{Rectangle Modules}\label{sec:rectangle-modules}

The notions introduced above make sense for an arbitrary poset $\PP$. Throughout the remainder of this paper, we will mainly work with $\R^n$-persistence modules, where $\R^n$ is equipped with the product order. That is, for $\bx=(x_1,\ldots,x_n)$ and
$\by=(y_1,\ldots,y_n)$ in $\R^n$,
\[
\bx\leq\by \quad\text{if and only if}\quad x_i\leq y_i \quad\text{for all } 1\leq i\leq n.
\]
For $\e\in\R$, we also use $\e$ to denote the diagonal vector $(\e,\ldots,\e)\in\R^n$ whenever there is no ambiguity.

\begin{definition}[Rectangle interval]
An interval $R\subseteq\R^n$ is called a \emph{rectangle interval} if it is of one of the following types:
\begin{enumerate}
    \item A \emph{bounded rectangle} of the form $R=\prod_{i=1}^n R_i$, where each $R_i\subseteq\R$ is a nonempty bounded interval.
    \item An \emph{up-set} of the form $R=\{\bx\in\R^n:\bp\leq\bx\}=\prod_{i=1}^n[p_i,\infty)$, for some $\bp=(p_1,\ldots,p_n)\in\R^n$.
    \item A \emph{down-set} of the form $R=\{\bx\in\R^n:\bx\leq\bq\}=\prod_{i=1}^n(-\infty,q_i]$, for some $\bq=(q_1,\ldots,q_n)\in\R^n$.
\end{enumerate}
\end{definition}

\begin{definition}[Rectangle-decomposable module]
An interval-decomposable persistence module $\U$ is called \emph{rectangle-decomposable} if every interval $I\in B(\U)$ is a rectangle interval.
\end{definition}

To describe the endpoints of rectangle intervals, we adopt the decorated endpoint convention of~\cite[Section~4.1]{bakke2021stability}. For an interval $I\subseteq\R$, a finite lower endpoint $a\in\R$ is written as $a^-$ if it belongs to $I$ and as $a^+$ otherwise. Similarly, a finite upper endpoint $b\in\R$ is written as $b^+$ if it belongs to $I$ and as $b^-$ otherwise. Unbounded lower and upper endpoints are denoted by $(-\infty)^+$ and $(+\infty)^-$, respectively.

The decorated endpoints are ordered by
\[
a^-<a^+,\qquad a^\sigma<b^\tau \quad\text{whenever }a<b,
\]
where $\sigma,\tau\in\{-,+\}$. Addition of a real number preserves the decoration, that is, for $a,t\in\R,\; \sigma\in\{-,+\}$, $a^\sigma+t=(a+t)^\sigma$.

These conventions extend naturally to rectangle intervals. For a rectangle interval $R=\prod_{i=1}^n R_i\subseteq\R^n$, we write
\[
\min R=(\min R_1,\ldots,\min R_n),\qquad \max R=(\max R_1,\ldots,\max R_n)
\]
for its decorated lower and upper endpoint vectors, respectively, where $\min R_i$ and $\max R_i$ denote the decorated lower and upper endpoints of $R_i$. We equip the set of decorated endpoint vectors with the product order and define addition of real vectors coordinatewise. All inequalities between decorated endpoint vectors are taken with respect to the product order.

\begin{remark}[Terminology]
    Below, we will generally take the word \emph{rectangle} to mean \emph{bounded rectangle}, and will specifically refer to unbounded rectangles as \emph{up-sets} or \emph{down-sets}.
\end{remark}

\subsection{Interleaving Distance}

On interval-decomposable persistence modules we consider two widely studied extended pseudometrics. The first is the interleaving distance, which is more natural from a theoretical perspective, but is NP-hard to compute in general~\cite{bjerkevik2019computing}. The second is the bottleneck distance, which is computationally more tractable, but can differ from the interleaving distance.

We begin by defining shift functors and transition morphisms for $\R^n$-persistence modules, which are then used to define the interleaving distance. Let $\Rnmod$ denote the \emph{category of $\R^n$-persistence modules}.

\begin{definition}[Shift functor]
Let $\e\in\R$. The \emph{$\e$-shift functor} $(\cdot)(\e):\Rnmod\rightarrow\Rnmod $ is defined as follows. For an $\R^n$-persistence module $U$, set $U(\e)(\bp)=U(\bp+\e)$ for every $\bp\in\R^n$, with transition maps $\transition{(\bp,\bq)}{U(\e)} = \transition{(\bp+\e,\bq+\e)}{U}$
for $\bp\leq \bq$. For a morphism $f:U\to V$, its $\e$-shift $f(\e):U(\e)\to V(\e)$ is defined pointwise by $f(\e)_{\bp}=f_{\bp+\e}$.
\end{definition}

For a subset $I\subseteq \R^n$ and $\e\in\R$, its \emph{$\e$-shift} is defined by $I(\e)\coloneqq \{\bp\in\R^n \mid \bp+\e\in I\}$. Then the shift of the characteristic module $C^I$ is again a characteristic module, namely
\(
C^I(\e)=C^{I(\e)}.
\)

\begin{definition}[Transition morphism]
Let $U$ be an $\R^n$-persistence module and let $\e\geq 0$. The \emph{$\e$-transition morphism} $\transition{\e}{U}:U\longrightarrow U(\e)$ is defined pointwise by $(\transition{\e}{U})_{\bp} \coloneqq \transition{(\bp,\bp+\e)}{U} : U(\bp)\longrightarrow U(\bp+\e)$, for every $\bp\in\R^n$. In particular, \( \transition{0}{U}=\Id.\)
\end{definition}

\begin{definition}[Interleaving distance]\label{def:interleaving-distance} 
Let $U$ and $V$ be $\R^n$-persistence modules and let $\e\geq 0$. An \emph{$\e$-interleaving} between $U$ and $V$ is a pair of morphisms $ f:U\to V(\e)$ and $g:V\to U(\e)$, such that 
$g(\e)\circ f=\transition{2\e}{U}$ and $f(\e)\circ g=\transition{2\e}{V}$.

If such an $\e$-interleaving exists, we say that $\U$ and $\V$ are \emph{$\e$-interleaved}. Two intervals $I,J\subseteq\R^n$ are said to be \emph{$\e$-interleaved} if their corresponding characteristic modules $\C^I$ and $\C^J$ are $\e$-interleaved.

The \emph{interleaving distance} between $\U$ and $\V$ is defined by 
\[ 
d_I(U,V) \coloneqq \inf\left\{ \e\geq 0 \ \middle|\ U\text{ and }V\text{ are }\e\text{-interleaved} \right\}. 
\] 
\end{definition} 

\begin{remark}
If $U$ and $V$ are not $\e$-interleaved for any $\e\geq 0$, then \( d_I(U,V)=\infty.\) Thus, the interleaving distance takes values in $[0,\infty]$ and defines an extended pseudometric on the class of $\R^n$-persistence modules.
\end{remark}

\begin{definition}[$2\e$-significant and $2\e$-trivial] 
Let $U$ be an $\R^n$-persistence module and let $\e\geq 0$. We say that $U$ is \emph{$2\e$-trivial} if \( \transition{2\e}{U}=0, \) and \emph{$2\e$-significant} otherwise. Equivalently, $\U$ is $2\e$-trivial if and only if it is $\e$-interleaved with the zero module. An interval $I\subseteq\R^n$ is called \emph{$2\e$-trivial} if $\C^I$ is $2\e$-trivial, and \emph{$2\e$-significant} otherwise. 
\end{definition}

The following lemmas show that the type of rectangle interval is preserved under finite interleavings. Consequently, we may study interleavings separately within each type.

\begin{lemma}[{\cite[Lemma~4.5]{bakke2021stability}}]
\label{lemma: morphsism cri}
Let $I,J\subseteq\mathbb{R}^n$ be nonempty rectangle
intervals, with decorated endpoints.
Then the following hold:
\begin{enumerate}
    \item There exists a nonzero morphism $f:\C^I\rightarrow\C^J$
    if and only if $\min J\leq\min I$, $\max J\leq\max I$ and $I\cap J\neq\emptyset$.

    \item If $I$ and $J$ are rectangular up-sets,
    there exists a nonzero morphism
    $f:\C^I\rightarrow\C^J$ if and only if $\min J\leq\min I$.

    \item If $I$ and $J$ are rectangular down-sets, there exists a nonzero morphism
    $f:\C^I\rightarrow\C^J$ if and only if $
    \max J\leq\max I$.
\end{enumerate}
\end{lemma}

\begin{lemma}\label{lemma:different-type-composition}
Let $I$, $J$, and $K$ be rectangle intervals.
\begin{enumerate}
    \item Suppose $I$ and $K$ are of the same type, while $J$ is of a different type. Then $g\circ f=0$ for any morphisms $f:\C^I\to\C^J$ and $g:\C^J\to\C^K$.

    \item If $\C^I$ and $\C^J$ are
    $\varepsilon$-interleaved for some finite
    $\varepsilon\geq 0$, then $I$ and $J$
    are of the same type.
\end{enumerate}
\end{lemma}

\begin{proof}
The first assertion is
\cite[Lemma~4.6]{bakke2021stability}. For the second, suppose that $I$ and $J$ are
of different types and that $\C^I$ and $\C^J$
are $\varepsilon$-interleaved. The first assertion implies $g(\varepsilon)\circ f=0$ and $f(\varepsilon)\circ g=0$. Hence the interleaving identities give $\varphi_{2\varepsilon}^{\C^I}=0$ and $\varphi_{2\varepsilon}^{\C^J}=0$. However, since $I$ and $J$ have different
types, at least one is an up-set or a
down-set. Its $2\varepsilon$-transition
morphism is nonzero for every finite
$\varepsilon$, a contradiction.
\end{proof}

\subsection{Hausdorff and Bottleneck Distances}
We next introduce two ways of comparing interval-decomposable persistence modules through the interval summands appearing in their barcodes. Both the Hausdorff and bottleneck distances use the interleaving distance between interval modules, but differ in how intervals from the two barcodes are allowed to correspond. 

The Hausdorff distance is the classical construction from metric geometry and topology; see, for example,~\cite{hausdorff1978grundzuge, burago2001course}. The bottleneck distance is standard in one-parameter persistence; see, for example,~\cite{landi1997new,cohen2007stability}. Related formulations have also been considered in the multiparameter setting~\cite{botnan2018algebraic}. 

We use the formulation of Hausdorff and bottleneck distances developed in \cite{ali2026hausdorff}, where barcodes are treated as multisets and unmatched intervals are compared with the zero interval.

\begin{definition}[$\e$-correspondence and Hausdorff distance] \label{def:hausdorff dis} 
Let $\e\geq 0$. A submultiset $
\sigma\subseteq B(\U)\times B(\V) $ is called an \emph{$\e$-correspondence} if the following conditions are satisfied:
\begin{itemize} 
\item for every $(I,J)\in\sigma$, the interval modules $\C^I$ and $\C^J$ are $\e$-interleaved; 
\item every occurrence of an interval $I\in B(\U)$ that does not appear in a pair of $\sigma$ is $2\e$-trivial; 
\item every occurrence of an interval $J\in B(\V)$ that does not appear in a pair of $\sigma$ is $2\e$-trivial. 
\end{itemize} 
The \emph{Hausdorff distance} between $\U$ and $\V$ is defined by 
\[ 
d_H(\U,\V) \coloneqq \inf\left\{ \e\geq 0 \;\middle|\; \text{there exists an $\e$-correspondence between $\U$ and $\V$} \right\}. 
\] 
\end{definition} 

\begin{definition}[$\e$-matching and bottleneck distance] \label{def:bottleneck dist} 
Let $\e\geq 0$. An $\e$-correspondence $\sigma\subseteq B(\U)\times B(\V)$ is called an \emph{$\e$-matching} if, in addition, 
\begin{itemize} 
\item every occurrence of $I\in B(\U)$ appears in at most one pair of $\sigma$;
\item every occurrence of $J\in B(\V)$ appears in at most one pair of $\sigma$.
\end{itemize} 
The \emph{bottleneck distance} between $\U$ and $\V$ is defined by 
\[ 
d_B(\U,\V) \coloneqq \inf\left\{ \e\geq 0 \;\middle|\; \text{there exists an $\e$-matching between $\U$ and $\V$} \right\}.
\] 
\end{definition} 

\begin{remark}\label{rem:hausdorff remk}
If multiplicities in the barcodes are ignored, Definition~\ref{def:hausdorff dis} recovers the usual Hausdorff distance. More precisely, consider the collection of interval modules over $\R^n$, together with the zero module, equipped with the interleaving distance $d_I$. Then $d_H(\U,\V)$ is the Hausdorff distance between the sets
\[
\{\C^I \mid I\in B(\U)\}\cup\{\vZero\}
\qquad\text{and}\qquad
\{\C^J \mid J\in B(\V)\}\cup\{\vZero\}.
\]
\end{remark}

\subsection{Length Structures on Metric Spaces}

We recall some standard notions involving path lengths in metric geometry. Our exposition works at the level of extended pseudometric spaces, in order to be applicable to the interleaving and bottleneck distances. Throughout this subsection, an extended pseudometric space $(X,d)$ is equipped with the topology generated by the open balls $B_d(x,r)=\{y\in X:d(x,y)<r\}$, where $x\in X$ and $0<r<\infty$. All paths are continuous with respect to this topology, and we use the convention $\inf \emptyset=\infty$.

\begin{definition}[Path length]
Let $(X,d)$ be an extended pseudometric space. The length of a continuous path $\gamma:[a,b]\to X$ is
\[
\len_{d}(\gamma)
=
\sup\left\{
\sum_{i=1}^{k}
d\bigl(\gamma(t_{i-1}),\gamma(t_i)\bigr)
\;\middle|\; a=t_0<t_1<\cdots<t_k=b
\right\}.
\]
A path is called \emph{rectifiable} if its length is finite.
\end{definition}

The notion of path length is used to define several metric structures. 

\begin{definition}[Intrinsic distance, length and geodesic spaces]
Let $(X,d)$ be an extended pseudometric space.
The \emph{intrinsic distance} induced by $d$ is defined by
\[
 \hat d(x,y)
=
\inf\left\{
\len_{d}(\gamma)
\;\middle|\;
\gamma:[0,1]\to X \text{ is continuous},
\ \gamma(0)=x,\ \gamma(1)=y
\right\}.
\]
In particular, $\hat d(x,y)=\infty$ if no rectifiable path joins $x$ to $y$. The space $(X,d)$ is called a
\emph{length space} if $d=\hat d$, and a \emph{geodesic space} if every finite distance is realized as the length of a continuous path.
\end{definition}

\begin{remark}
The intrinsic distance $\hat d$ is an extended pseudometric, and $d(x,y)\leq\hat d(x,y)$ for all $x,y\in X$.
\end{remark}

\section{Interpolation of Persistence Modules}\label{sec:interpolation}

In this section, we discuss interpolations between persistence modules which respect interleaving distances in a certain sense. We first extend the classical Interpolation Lemma of~\cite{chazal2009proximity} to multiparameter persistence modules. As was mentioned in the introduction, the intention was to use such an interpolation result to prove the Main Theorem, Theorem~\ref{theorem: dI^=db}, but it turns out that it does not apply, since the constructed interpolations do not necessarily stay in the space of rectangle-decomposable modules. Nonetheless, we include the construction here, as it may be of independent interest. Moreover, it motivates the idea of constructing interpolations which do preserve rectangle decomposability, which is the main tool introduced in this section, in Section \ref{sec:interpolation_rectangle_modules}.

\subsection{Interpolation for Multiparameter Modules}

The goal of this subsection is to prove the following.

\begin{proposition}\label{prop: interpolation}
    Let $\U$ and $\V$ be $\e$-interleaved $\R^{n}$-persistence modules. Then there exists a parameterized family of persistence modules $(U_t :t\in[-\frac{\e}{2},\frac{\e}{2}])$ such that $U_{-\frac{\e}{2}}\cong \U$ and $U_{\frac{\e}{2}}\cong \V$ and $U_{t_1}, U_{t_2}$ are $|t_1-t_2|$-interleaved for all $t_1,t_2\in [-\frac{\e}{2},\frac{\e}{2}]$.
\end{proposition}

The constructive proof of this result is closely related to the one-parameter interpolation of Chazal et al.~\cite[Lemmas~4.6  and~4.7]{chazal2009proximity} (see also~\cite[Chapter~4]{review-cdgo2016}). It is also related to the approach of Bubenik, de Silva, and Nanda~\cite[Proposition~4.2 and Theorem~4.3]{bubenik_desilva_nanda2017}, which uses Kan extensions and images and can be adapted to the multiparameter setting. In the multiparameter setting, Vipond~\cite[Corollary~3.5.5]{review-vipond2021} showed that the space of finitely presented persistence modules equipped with the interleaving distance is an extended length space by constructing minimizing paths through interpolation of compatible presentations. Our construction proceeds directly from a given interleaving using pointwise images, without requiring finite presentations.We first introduce the necessary preliminary concepts.

To interpolate between $\R^n$-persistence modules, we first
view them as modules over certain slices of $\R^{2n}$.
For fixed $t\in\R$, define
\begin{equation}\label{eqn:Del_epsilon}
\Del_t \coloneqq \{(\x{1}-t,\x{2}-t,\ldots,\x{n}-t,\x{1}+t,\x{2}+t,\ldots, \x{n}+t) \mid \bx=(x_1,\ldots,x_n) \in \R^n\},
\end{equation}
and let $\iota_t:\R^n\longrightarrow\Del_t$, where $\iota_t(\bx)=(\bx-t,\bx+t)$. For $s,t\in\R$ and $\bx,\by\in\R^n$, we have $\iota_s(\bx)\leq\iota_t(\by) \text{ if and only if } \bx+|s-t|\leq\by$.
In particular, $\iota_t$ is an isomorphism of posets from
$\R^n$ onto $\Del_t$, equipped with the order inherited
from $\R^{2n}$. We use this isomorphism to identify
persistence modules over $\Del_t$ with
$\R^n$-persistence modules.

\begin{lemma}\label{embedding prop}
Let $\e\geq0$, and let $\U$ and $\V$ be
$\e$-interleaved $\R^n$-persistence modules.
Then there exists a persistence module $\W$ over
$\Del_{-\e/2}\cup\Del_{\e/2}$ whose restrictions to
$\Del_{-\e/2}$ and $\Del_{\e/2}$ are isomorphic to
$\U$ and $\V$, respectively, under the identifications above.
\end{lemma}

\begin{proof}
Fix interleaving morphisms $f:\U\rightarrow\V(\e)$ and $g:\V\longrightarrow\U(\e)$. Their components satisfy
\[
\begin{aligned}
g_{\bx+\e}\circ f_{\bx}
&=
\transition{(\bx,\bx+2\e)}{\U},\\
f_{\bx+\e}\circ g_{\bx}
&=
\transition{(\bx,\bx+2\e)}{\V}
\end{aligned}
\]
for every $\bx\in\R^n$. If $\e=0$, these identities show that $f$ and $g$ are inverse natural isomorphisms, and $\Delta_{-\varepsilon/2} = \Delta_{\varepsilon/2} = \Delta_{0}$. In this case, it is easy to check that the module $W$ defined by $W(\iota_0(\bx)) \coloneqq U(\bx)$ has the desired properties.

We assume throughout the rest of the proof that $\e > 0$. Then the two slices (i.e., the sets $\Delta_{-\e/2}$ and $\Delta_{\e/2}$) are disjoint, so we may define $\W(\iota_{-\e/2}(\bx))=\U(\bx)$ and $\W(\iota_{\e/2}(\bx))=\V(\bx)$. For comparable points in the same slice, we use the
corresponding structure maps of $\U$ or $\V$, so it remains to define structure maps for points in different slices. Suppose 
\[
\bp=\iota_{-\e/2}(\bx),
\qquad
\bq=\iota_{\e/2}(\by),
\qquad
\bp\leq\bq.
\]
Then $\bx+\e\leq\by$, and we define
\[
\transition{(\bp,\bq)}{\W}
\coloneqq
\transition{(\bx+\e,\by)}{\V}\circ f_{\bx}.
\]
Similarly, if
\[
\bp=\iota_{\e/2}(\bx),
\qquad
\bq=\iota_{-\e/2}(\by),
\qquad
\bp\leq\bq,
\]
then again $\bx+\e\leq\by$, and we define
\[
\transition{(\bp,\bq)}{\W}
\coloneqq
\transition{(\bx+\e,\by)}{\U}\circ g_{\bx}.
\]
This defines a linear map
\[
\transition{(\bp,\bq)}{\W}:
\W(\bp)\longrightarrow\W(\bq)
\]
for every comparable pair
$\bp\leq\bq$ in $\Del_{-\e/2}\cup\Del_{\e/2}$. 

We need to check that these structure maps yield a well-defined module, i.e., that $\varphi^W_{(\bp,\bp)}$ is the identity map, and that $\varphi^W_{(\bq,\br)} \circ \varphi^W_{(\bp,\bq)} = \varphi^W_{(\bp,\br)}$ for every chain $\bp \leq \bq \leq \br$. The first property follows immediately, by construction. The proof of the second property is case-dependent: if all three points lie in the same slice, the required
identity follows from the functoriality of $\U$ or $\V$, and if the chain changes slices once, it follows from
functoriality and the naturality of $f$ or $g$. It only remains to consider chains that change slices twice.

To handle the remaining case, suppose, without loss of generality, that
\[
\bp=\iota_{-\e/2}(\bx),
\qquad
\bq=\iota_{\e/2}(\by),
\qquad
\br=\iota_{-\e/2}(\bz).
\]
Then $\bx+\e\leq\by$ and $\by+\e\leq\bz$. Therefore,
\[
\begin{aligned}
\transition{(\bq,\br)}{\W}
\circ\transition{(\bp,\bq)}{\W}
&=
\transition{(\by+\e,\bz)}{\U}
\circ g_{\by}
\circ\transition{(\bx+\e,\by)}{\V}
\circ f_{\bx}\\
&=
\transition{(\by+\e,\bz)}{\U}
\circ\transition{(\bx+2\e,\by+\e)}{\U}
\circ g_{\bx+\e}\circ f_{\bx}\\
&=
\transition{(\bx+2\e,\bz)}{\U}
\circ\transition{(\bx,\bx+2\e)}{\U}\\
&=
\transition{(\bx,\bz)}{\U}\\
&=
\transition{(\bp,\br)}{\W}.
\end{aligned}
\]
Here the second equality uses the naturality of $g$,
and the third uses the functoriality of $\U$ and the
interleaving identity $g_{\bx+\e}\circ f_{\bx}
=
\transition{(\bx,\bx+2\e)}{\U}$.

Thus $\W$ is a persistence module over
$\Del_{-\e/2}\cup\Del_{\e/2}$.
Under the identifications above, its restrictions to
the two slices equal $\U$ and $\V$ up to isomorphism, respectively,
by construction.
\end{proof}

The following lemma is a straightforward extension of a basic fact of linear algebra to the persistence module setting. The proof is elementary, so we omit it.

\begin{lemma}\label{lemma: comp. iso}
Let $\U$, $\V$, and $\W$ be persistence modules over $\R^{n}$, and let $f:\U\to\V \text{ and } g:\V\to\W$ be morphisms. Suppose that $f$ is surjective and $g$ is injective. Then $\im(g\circ f)$ is isomorphic to $\V$.
\end{lemma}

We are now prepared to prove the main result of this subsection.

\begin{proof}[Proof of Proposition \ref{prop: interpolation}]
    Let $\U$ and $\V$ be $\e$-interleaved $\R^{n}$-persistence modules. Fix morphisms $f:\U\to\V(\e)$ and $g:\V\to\U(\e)$
defining an $\e$-interleaving between $\U$ and $\V$. Define a persistence module $\W$ over $\Del_{-\frac{\e}{2}}\cup \Del_{\frac{\e}{2}}$, where $\W|_{\Del_{-\frac{\e}{2}}}\cong \U$ and $\W|_{\Del_{\frac{\e}{2}}}\cong \V$, via the construction used in the proof of Lemma~\ref{embedding prop}. The idea is to define a persistence module $\overline{W}$ over \(
\Del_{[-\frac{\e}{2},\frac{\e}{2}]}
\coloneqq
\bigcup_{t\in[-\frac{\e}{2},\frac{\e}{2}]}\Del_t
\subseteq\R^{2n}
\),
  where $\Del_{t}$ is as defined in \eqref{eqn:Del_epsilon}, such that $\overline{\W}|_{\Del_{-\frac{\e}{2}}}\cong \U$, $\overline{\W}|_{\Del_{\frac{\e}{2}}}\cong \V$ and for any $t_{1},t_{2}\in [-\frac{\e}{2},\frac{\e}{2}]$, $\overline{\W}|_{\Del_{t_{1}}}$, $\overline{\W}|_{\Del_{t_{2}}}$ are $|t_{2}-t_{1}|$-interleaved. Define four persistence modules $K,L,M,$ and $N$ over $\Del_{[-\frac{\e}{2},\frac{\e}{2}]}\subset\R^{2n}$:
  \[
  K(\bx,\by) \coloneqq U\left(\bx-\frac{\e}{2}\right), \quad L(\bx,\by)\coloneqq V\left(\by-\frac{\e}{2}\right), \quad M(\bx,\by)\coloneqq U\left(\by+\frac{\e}{2}\right), \quad N(\bx,\by)\coloneqq V\left(\bx+\frac{\e}{2}\right),
  \]
  with transition morphisms defined by
  \begin{align*}
  \transition{\left( (\bx,\by),(\bx^{'},\by^{'}) \right)}{\K}&\coloneqq\transition{\left( \bx-\frac{\e}{2},\bx^{'}-\frac{\e}{2} \right)}{\U}, \quad \transition{\left( (\bx,\by),(\bx^{'},\by^{'}) \right)}{\LL}\coloneqq \transition{\left( \by-\frac{\e}{2},\by^{'}-\frac{\e}{2} \right)}{\V}, \\
  \transition{\left( (\bx,\by),(\bx^{'},\by^{'}) \right)}{\M}&\coloneqq \transition{\left( \by+\frac{\e}{2},\by^{'}+\frac{\e}{2} \right)}{\U}, \quad
  \transition{\left( (\bx,\by),(\bx^{'},\by^{'}) \right)}{\N} \coloneqq \transition{\left( \bx+\frac{\e}{2},\bx^{'}+\frac{\e}{2} \right)}{\V}.
  \end{align*}

Now define the maps $\overline{\vOne}_{\U}:\K\to\M$, $\overline{\vOne}_{\V}:\LL\to\N$, $\overline{f}:\K\to\N$, and $\overline{g}:\LL\to\M$ componentwise at $(\bx,\by)$ satisfying $\bx-\frac{\e}{2}\leq\by+\frac{\e}{2}$ and $\by-\frac{\e}{2}\leq\bx+\frac{\e}{2}$ by
\begin{align*}
(\overline{\vOne}_{\U})_{(\bx,\by)}
&=\transition{\left(\bx-\frac{\e}{2},
\by+\frac{\e}{2}\right)}{\U},
&
(\overline{\vOne}_{\V})_{(\bx,\by)}
&=\transition{\left(\by-\frac{\e}{2},
\bx+\frac{\e}{2}\right)}{\V},\\
\overline{f}_{(\bx,\by)}
&=f_{\bx-\frac{\e}{2}},
&
\overline{g}_{(\bx,\by)}
&=g_{\by-\frac{\e}{2}}.
\end{align*}

Using these four morphisms, we define a new morphism $\Omega$ from the persistence module $\K \oplus \LL$ to $\M \oplus \N$ over $\Del_{[-\frac{\e}{2},\frac{\e}{2}]}$ through the following matrix

\[
\Omega=
\begin{bmatrix}
\overline{\vOne}_{\U} & \overline{g} \\
\overline{f} & \overline{\vOne}_{\V}
\end{bmatrix} : \K\oplus \LL \longrightarrow \M \oplus \N
\]
Set $\overline{\W}=\operatorname{im}(\Omega)$.
For each $t\in[-\frac{\e}{2},\frac{\e}{2}]$, define
the $\R^n$-persistence module $U_t$ by
\[
U_t(\bx)=\overline{\W}(\bx-t,\bx+t),
\]
with structure maps inherited from $\overline{\W}$.
We claim that $(U_t)_{t\in[-\frac{\e}{2},\frac{\e}{2}]}$
is the required family.

\noindent \textbf{Step 1.  $\overline{\W}|_{\Del_{-\frac{\e}{2}}}$ is isomorphic to $\U$.} Restricting $\Omega$ to $\Del_{-\frac{\e}{2}}$ gives 
\[
\begin{bmatrix}
\Id & g(-\e) \\
f & \transition{2\e}{\V(-\e)}
\end{bmatrix} : \U \oplus \V\left(-\e\right) \to \U \oplus \V\left(\e\right)
\]
Since $\transition{2\e}{\V(-\e)}=f \circ g(-\e)$, this matrix factors as 
\[
\begin{bmatrix}
\Id & g(-\e) \\
f & \transition{2\e}{\V(-\e)}
\end{bmatrix} =\Omega_{2}\circ \Omega_{1},
\]
where 
\[ \Omega_{1}=
\begin{bmatrix}
\Id & g(-\e) 
\end{bmatrix} 
\quad \text{and} \quad \Omega_{2}=
\begin{bmatrix}
\Id  \\
f 
\end{bmatrix}.
\]
Explicitly, 
\[
\U\oplus\V(-\e) \xrightarrow{\Omega_{1}} \U \xrightarrow{\Omega_{2}}\U\oplus\V(\e).
\]
Here $\Omega_{1}$ is a surjective module morphism and $\Omega_{2}$ is an injective module morphism. Hence, Lemma~\ref{lemma: comp. iso} implies
$U_{-\frac{\e}{2}}\cong\U$.

\noindent \textbf{Step 2.  $\overline{\W}|_{\Del_{\frac{\e}{2}}}$ is isomorphic to $\V$.} This step is very similar to Step 1, so we omit a detailed proof.

\noindent \textbf{Step 3. $\U_{t_{1}}\cong \overline{W}|_{\Del_{t_{1}}}$ and $\U_{t_{2}}\cong \overline{W}|_{\Del_{t_{2}}}$ are $|t_{2}-t_{1}|$-interleaved for any $t_{1},t_{2}\in[-\frac{\e}{2},\frac{\e}{2}]$.} Without loss of generality, assume $t_{1}\leq t_{2}$. We define the maps
$U_{t_1}(\bp)\to U_{t_2}(\bp+t_2-t_1)$
and
$U_{t_2}(\bp)\to U_{t_1}(\bp+t_2-t_1)$
using the corresponding structure maps of $\overline{\W}$. Here $\U_{t_{1}}$ and $\U_{t_{2}}$ are persistence modules over $\R^{n}$. To prove that these are $|t_{2}-t_{1}|$-interleaved, we have to show that for $\bp\leq \bq\in \R^{n}$ the following diagrams commute.
\[
\begin{tikzcd}
U_{t_{1}}(\bp) \arrow[d, swap] \arrow[rr] && U_{t_{1}}(\bq) \arrow[d] \\
U_{t_{2}}(\bp+t_{2}-t_{1}) \arrow[rr] && U_{t_{2}}(\bq+t_{2}-t_{1})
\end{tikzcd}
\quad
\begin{tikzcd}
U_{t_{2}}(\bp) \arrow[d, swap] \arrow[rr] && U_{t_{2}}(\bq) \arrow[d] \\
U_{t_{1}}(\bp+t_{2}-t_{1}) \arrow[rr] && U_{t_{1}}(\bq+t_{2}-t_{1})
\end{tikzcd} 
\]
\[
\begin{tikzcd}
U_{t_{1}}(\bp) \arrow[r] \arrow[dr] & U_{t_{1}}(\bp+2(t_{2}-t_{1})) \\
& U_{t_{2}}(\bp+t_{2}-t_{1}) \arrow[u]
\end{tikzcd}
\quad
\begin{tikzcd}
U_{t_{2}}(\bp) \arrow[r] \arrow[dr] & U_{t_{2}}(\bp+2(t_{2}-t_{1})) \\
& U_{t_{1}}(\bp+t_{2}-t_{1}) \arrow[u]
\end{tikzcd}
\]
Indeed, it is straightforward to show that these commute by expressing them in the persistence module $\overline{W}$.

\end{proof}

The interpolation result above gives, from any given interleaving, an explicit path between the corresponding persistence modules. A related interpolation result appears in Scoccola~\cite[Theorem~4.4.2]{scoccola2020}, where this phenomenon is studied in the more general framework of locally persistent categories through coherent factorizations of interleavings. Scoccola's approach is categorical, while the construction above is explicit and specific to $\R^n$-persistence modules. As an immediate consequence, we have the following result.

\begin{proposition}\label{prop:length-space}
The space of $\R^n$-persistence modules is a length pseudometric space
with respect to the interleaving distance.
\end{proposition}

\subsection{On the Restriction of Interpolation to Rectangle-Decomposable Modules}\label{sec:restriction_rectangle_modules}
The preceding interpolation result gives a path between two $\e$-interleaved persistence modules. When both modules are rectangle-decomposable, a natural question is whether the intermediate modules are also rectangle-decomposable. The following example shows that this need not be the case for the interpolation constructed above, even when both modules are single rectangle interval modules over $\R^2$.

\begin{example}\label{ex:nonrectangle-interpolation}
Consider the rectangle intervals $I=[0,6]\times[0,6]$ and $J=[1,7]\times[-1,5]$,
and let $\U=\C^I$, $\V=\C^J$. Choose the morphisms
\[
f\colon U \longrightarrow V(1) \qquad\text{and}\qquad g\colon V\longrightarrow U(1),
\]
each equal to the identity where its source and target are both nonzero and to zero elsewhere. These maps give a $1$-interleaving between $\U$ and $\V$.

\begin{figure}[h]
\centering

\begin{minipage}[t]{0.45\textwidth}
\centering
\begin{tikzpicture}[scale=0.40]

    \fill[myPurple, opacity=0.90]
        (0,0) rectangle (6,6);

    \fill[myRed, opacity=0.50]
        (1,-1) rectangle (7,5);

    \node[above] at (6,6) {\tiny $(6,6)$};
    \node[above] at (7,5) {\tiny $(7,5)$};
    \node[below] at (0,0) {\tiny $(0,0)$};
    \node[below] at (1,-1) {\tiny $(1,-1)$};

\end{tikzpicture}
\caption{Intervals $I$ and $J$.}
\label{fig:intervals_I_J}
\end{minipage}
\hfill
\begin{minipage}[t]{0.50\textwidth}
\centering
\begin{tikzpicture}[scale=0.40]

    \filldraw[fill=gray!20, draw=black, very thick]
        (1.5,-0.5)
        -- (6.5,-0.5)
        -- (6.5,4.5)
        -- (5.5,4.5)
        -- (5.5,5.5)
        -- (0.5,5.5)
        -- (0.5,0.5)
        -- (1.5,0.5)
        -- cycle;

    \node at (3.5,2.5) {$D$};

    \draw (0.5,0.1)--(0.5,-0.1)
        node[below] {\small $\frac12$};
    \draw (1.5,0.1)--(1.5,-0.1)
        node[below] {\small $\frac32$};
    \draw (5.5,0.1)--(5.5,-0.1)
        node[below] {\small $\frac{11}{2}$};
    \draw (6.5,0.1)--(6.5,-0.1)
        node[below] {\small $\frac{13}{2}$};

    \draw (0.1,-0.5)--(-0.1,-0.5)
        node[left] {\small $-\frac12$};
    \draw (0.1,0.5)--(-0.1,0.5)
        node[left] {\small $\frac12$};
    \draw (0.1,4.5)--(-0.1,4.5)
        node[left] {\small $\frac92$};
    \draw (0.1,5.5)--(-0.1,5.5)
        node[left] {\small $\frac{11}{2}$};

    \draw[->] (-1,0) -- (7.2,0) node[right] {$x$};
    \draw[->] (0,-1) -- (0,6.2) node[above] {$y$};

\end{tikzpicture}
\caption{The support $D$ of the midpoint module $\U_0$.}
\label{fig:midpoint_support}
\end{minipage}

\end{figure}

We now consider the interpolation constructed in Proposition~\ref{prop: interpolation}. Since $\U$ and $\V$ are $1$-interleaved, the interpolating family is indexed by
\[
t\in\left[-\frac12,\frac12\right].
\]
In particular, consider the midpoint slice $\Delta_0$. The morphism $\Omega$ restricts to
\[
\begin{bmatrix}
\transition{1}{\U(-\frac{1}{2})}
&
g(-\frac{1}{2})
\\[1mm]
f(-\frac{1}{2})
&
\transition{1}{\V(-\frac{1}{2})}
\end{bmatrix}: U\left(-\frac{1}{2}\right) \oplus V\left(-\frac{1}{2}\right) \longrightarrow U\left(\frac{1}{2}\right)\oplus V\left(\frac{1}{2}\right)
\]

 Let
\[
\mathbf a=\left(\frac12,\frac12\right).
\]
For each \(\bp\in\R^2\), the map at the midpoint is
\[
\Omega_{\bp}
=
\begin{bmatrix}
\transition{(\bp-\mathbf a,\bp+\mathbf a)}{\U}
&
g_{\bp-\mathbf a}
\\[1mm]
f_{\bp-\mathbf a}
&
\transition{(\bp-\mathbf a,\bp+\mathbf a)}{\V}
\end{bmatrix}.
\]
The four entries of \(\Omega_{\bp}\) are nonzero on the following
subsets of \(\R^2\):
\[
\begin{aligned}
A
&=
\left\{
\bp\in\R^2:
\transition{(\bp-\mathbf a,\bp+\mathbf a)}{\U}
\neq 0
\right\}
=
\left[\frac12,\frac{11}{2}\right]
\times
\left[\frac12,\frac{11}{2}\right],\\[1mm]
G
&=
\left\{
\bp\in\R^2:
g_{\bp-\mathbf a}\neq 0
\right\}
=
\left[\frac32,\frac{11}{2}\right]
\times
\left[-\frac12,\frac{11}{2}\right],\\[1mm]
F
&=
\left\{
\bp\in\R^2:
f_{\bp-\mathbf a}\neq 0
\right\}
=
\left[\frac12,\frac{13}{2}\right]
\times
\left[\frac12,\frac92\right],\\[1mm]
B
&=
\left\{
\bp\in\R^2:
\transition{(\bp-\mathbf a,\bp+\mathbf a)}{\V}
\neq 0
\right\}
=
\left[\frac32,\frac{13}{2}\right]
\times
\left[-\frac12,\frac92\right].
\end{aligned}
\]
Therefore,
\[
\Omega_{\bp}\neq 0
\quad\Longleftrightarrow\quad
\bp\in A\cup G\cup F\cup B.
\]
Since
\[
\U_0(\bp)=\im(\Omega_{\bp}),
\]
the support of the midpoint module
\(\U_0=\overline{\W}|_{\Delta_0}\) is
\[
D=A\cup G\cup F\cup B.
\]

We next determine the dimension of $\U_0(\bp)$. At every
$\bp\in D$, the matrix $\Omega_{\bp}$ has rank one. Indeed, depending
    on $\bp$, the possible nonzero forms of $\Omega_{\bp}$ are
\[
\begin{bmatrix}1&0\\0&0\end{bmatrix},
\quad
\begin{bmatrix}1&1\\0&0\end{bmatrix},
\quad
\begin{bmatrix}1&0\\1&0\end{bmatrix},
\quad
\begin{bmatrix}1&1\\1&1\end{bmatrix},
\]
\[
\begin{bmatrix}0&1\\0&1\end{bmatrix},
\quad
\begin{bmatrix}0&0\\1&1\end{bmatrix},
\quad
\begin{bmatrix}0&0\\0&1\end{bmatrix}.
\]
Each of these matrices has rank one. Hence
\[
\dim U_0(\bp)
=
\begin{cases}
1,&\bp\in D,\\
0,&\bp\notin D.
\end{cases}
\]

We can also check directly that \(\U_0\) is not
rectangle-decomposable. Consider the points
\[
\mathbf p=\left(\frac12,\frac12\right),\qquad
\mathbf q=\left(\frac32,-\frac12\right),\qquad
\mathbf r=\left(\frac32,\frac12\right).
\]
These points belong to \(D\), and
\[
\mathbf p\leq\mathbf r,
\qquad
\mathbf q\leq\mathbf r.
\]
At these parameters,
\[
\Omega_{\mathbf p}
=
\begin{bmatrix}
1&0\\
1&0
\end{bmatrix},
\qquad
\Omega_{\mathbf q}
=
\begin{bmatrix}
0&1\\
0&1
\end{bmatrix},
\qquad
\Omega_{\mathbf r}
=
\begin{bmatrix}
1&1\\
1&1
\end{bmatrix}.
\]
Hence the three image spaces are one-dimensional, and both structure
maps
\[
\U_0(\mathbf p)\longrightarrow\U_0(\mathbf r),
\qquad
\U_0(\mathbf q)\longrightarrow\U_0(\mathbf r)
\]
are nonzero. Suppose, for contradiction, that
\[
\U_0\cong\bigoplus_{\alpha}\C^{R_\alpha}
\]
for some rectangles \(R_\alpha\). Since
\(\dim\U_0(\mathbf r)=1\), exactly one rectangle summand, say
\(\C^R\), is nonzero at \(\mathbf r\). The two nonzero structure
maps above imply that the same rectangle \(R\) contains both
\(\mathbf p\) and \(\mathbf q\).

However, every rectangle containing \(\mathbf p\) and \(\mathbf q\)
must also contain their coordinatewise minimum, in this case $\left(\frac12,-\frac12\right)$. This point does not belong to \(D\), and hence
\[
\U_0\left(\frac12,-\frac12\right)=0,
\]
which is a contradiction. Therefore, \(\U_0\) is not
rectangle-decomposable.
\end{example}

Thus, the failure to preserve rectangle decomposability is already present at the level of single rectangle interval modules. In particular, the interpolation of Proposition~\ref{prop: interpolation} is not adapted to the geometry of the class of rectangle intervals.

\subsection{Interpolation Between Rectangle Modules}\label{sec:interpolation_rectangle_modules}
Example~\ref{ex:nonrectangle-interpolation} shows that the interpolation
of Proposition~\ref{prop: interpolation} can leave the class of rectangle
modules. In this section, we construct an alternative interpolation between rectangle modules, which preserves their rectangle structure. Our goal is to prove the following.

\begin{proposition}\label{prop: rect decom interpolation}
The following interpolating families exist for rectangle modules.
\begin{enumerate}
\item Suppose $I,J$ are $\e$-interleaved rectangle intervals of the
same type and at least one is $2\e$-significant. There is a family
$(I^t)_{0\leq t\leq\e}$ of rectangle intervals of that type, with
$I^0=I$ and $I^\e=J$, such that
\[
 d_I(\C^{I^s},\C^{I^t})\leq |s-t|
  \qquad\text{for all }s,t\in[0,\e].
\]
If $\e=d_I(\C^I,\C^J)$, then $d_I(\C^{I^s},\C^{I^t})=|s-t|$
for all $s,t\in[0,\e]$.

\item Suppose $I$ is a $2\e$-trivial rectangle interval. There is a
family $(I^t)_{0\leq t\leq\e}$ of rectangle intervals or empty sets,
with $I^0=I$ and $I^\e=\emptyset$, such that
\[
  d_I(\C^{I^s},\C^{I^t})\leq |s-t|,
  \qquad d_I(\C^{I^t},\vZero)\leq \e-t
  \qquad (s,t\in[0,\e]).
\]
The reversed family $J^t=I^{\e-t}$ interpolates from $\vZero$ to
$\C^I$ and satisfies
\[
  d_I(\C^{J^s},\C^{J^t})\leq |s-t|,
  \qquad d_I(\vZero,\C^{J^t})\leq t
  \qquad (s,t\in[0,\e]).
\]
\end{enumerate}
\end{proposition}

The proof uses the following lemma.

\begin{lemma}\label{lemma: I,J int. crit.}
Let $I,J$ be nonempty rectangle intervals of the same type and let
$\e\geq0$. If their decorated corners satisfy
\begin{equation}\label{eq:rect-interp-corners}
  \min I-\e\leq\min J\leq\min I+\e,\qquad
  \max I-\e\leq\max J\leq\max I+\e,
\end{equation}
then $\C^I$ and $\C^J$ are $\e$-interleaved. If at least one of $I,J$
is $2\e$-significant, these bounds are also necessary. In that case an
$\e$-interleaving exists if and only if there are nonzero morphisms
$\C^I\to\C^J(\e)$ and $\C^J\to\C^I(\e)$.
\end{lemma}

\begin{proof}
Define
$f:\C^I\to\C^J(\e)$ and $g:\C^J\to\C^I(\e)$ by the identity wherever
source and target are both nonzero, and by zero elsewhere. To check
naturality of $f$, consider the nontrivial case where $\bx\leq\by$ with $\bx\in I$ and $\by+\e\in J$. Then $\bx + \e \in J$, since our assumptions give
\[
\min J \leq \min I + \e \leq \bx + \e \leq \by + \e \leq \max J.
\]
By similar reasoning, $\by\in I$. This is enough to show commutativity of the diagram for $f$. The same argument applies to $g$.

Whenever $\bx,\bx+2\e\in I$, we have 
\[
\min J \leq \min I + \e \leq \bx + \e \leq \max I - \e \leq \max J,
\]
which implies $\bx+\e\in J$, so
\[
  g_{\bx+\e} \circ f_{\bx}=\transition{(\bx,\bx+2\e)}{\C^I}.
\]
If either endpoint is outside $I$, both sides vanish. Interchanging
$I$ and $J$ gives the other interleaving identity.

If either rectangle is $2\e$-significant, one of the interleaving
composites is nonzero, so both morphisms in any $\e$-interleaving are
nonzero. Applying Lemma~\ref{lemma: morphsism cri} to nonzero morphisms
in both directions gives \eqref{eq:rect-interp-corners}.
\end{proof}

Given bounded rectangles $I$, with numerical lower and upper corners $\ba,\bb$, and $J$, with numerical lower and upper corners $\bc,\bd$, set
\[
  \Delta(I,J) \coloneqq \max\{\|\ba-\bc\|_\infty,\|\bb-\bd\|_\infty\} \quad \mbox{and} \quad w(I) \coloneqq \min_{1\leq i\leq n}(b_i-a_i).
\]
Batan, Landi, and Pamuk provide an explicit formula for interleaving distance between rectangle modules in~\cite[Theorem~A and Remark~3.13]{batan_landi_pamuk2025}, which is expressed in our notation as
\begin{equation}\label{eq:blp-rectangle-distance}
  d_I(\C^I,\C^J)
  =\min\left\{\Delta(I,J),\frac12\max\{w(I),w(J)\}\right\}.
\end{equation}
The first term suggests interpolating the corners affinely, which is essentially the strategy used to prove the desired proposition.

\begin{proof}[Proof of Proposition \ref{prop: rect decom interpolation}]
Consider the first assertion of the proposition, and assume that we are in the nontrivial case, $\e>0$. By Lemma~\ref{lemma: I,J int. crit.}, the decorated corners
of $I,J$ satisfy \eqref{eq:rect-interp-corners}.
We define the interpolation explicitly; in the bounded case, let $I^t$ be the rectangle with numerical lower and upper corners given by 
\[
  \ba_t\coloneqq(1-t/\e)\ba+(t/\e)\bc,\qquad
  \bb_t\coloneqq(1-t/\e)\bb+(t/\e)\bd, 
\]
and in the unbounded case, keep infinite endpoints fixed.
Give each finite endpoint its decoration from $I$ for $t<\e$ and its
decoration from $J$ at $t=\e$.

Let $0\leq s<t \leq \e$. For bounded rectangles, the interleaving formula \eqref{eq:blp-rectangle-distance} gives
\[
  d_I(\C^{I^s},\C^{I^t})
  \leq\Delta(I^s,I^t)
  =\frac{t-s}{\e}\Delta(I,J)
  \leq t-s,
\]
and a similar estimate can be derived in the unbounded case. Moreover, if $\e=d_I(\C^I,\C^J)$, the triangle inequality gives
\[
  \e = d_I(C^I,C^J) \leq d_I(C^I,C^{I^s}) +  d_I(\C^{I^s},\C^{I^t}) + d_I(\C^{I^t},C^J)\leq s+d_I(\C^{I^s},\C^{I^t})+(\e-t).
\]
This proves the claimed equality.

For the second assertion, set
\[
  I^t=\{\bx\in\R^n:\bx-t,\bx+t\in I\}.
\]
We have $I^0=I$ and $I^\e=\emptyset$ by $2\e$-triviality. For $s<t$
and $h \coloneqq t-s$, convexity gives
\[
  I^t=\{\bx\in\R^n:\bx-h,\bx+h\in I^s\}.
\]
If $I^t$ is nonempty, its decorated corners are $\min I^s+h$ and
$\max I^s-h$, so Lemma~\ref{lemma: I,J int. crit.} gives an
$h$-interleaving. If $I^t$ is empty, then $I^s$ is $2h$-trivial
and the zero morphisms give the interleaving. Taking $t=\e$ shows that
$\C^{I^s}$ is $2(\e-s)$-trivial. Reversing the parameter gives the
assertions for $J^t$.
\end{proof}

\subsection{Length Space Structure}

The interpolation results above allow us to construct paths between rectangle modules without leaving the subspace. Using this construction on the matched summands of rectangle-decomposable persistence modules, we now show that the space of rectangle-decomposable persistence modules equipped with the bottleneck distance is a length space.

\begin{proposition}\label{prop: db is length metric}
The space of rectangle-decomposable persistence modules equipped with the bottleneck distance is a length space.
\end{proposition}
\begin{proof}
Let $\U$ and $\V$ be rectangle-decomposable persistence modules and 
\(
\delta=d_B(\U,\V).
\)
First, let $\gamma:[a,b]\to\mathcal R$ be any continuous path from $\U$ to $\V$. By definition, 
\[
\len_{d_{B}}(\gamma) = \sup\left\{ \sum_{i=1}^{k} d_{B}\bigl(\gamma(t_{i-1}),\gamma(t_i)\bigr) \;\middle|\; a=t_0<t_1<\ldots<t_k=b, \gamma(a)=U\text{ and } \gamma(b)=V\right\}.
\] 
Here, 
\(
d_B(\U,\V)\leq \len_{d_B}(\gamma).
\)
Taking the infimum over all paths joining $\U$ and $\V$, we obtain
\[
d_B(\U,\V)
\leq
\inf\left\{
\len_{d_{B}}(\gamma)
\;\middle|\;
\gamma \text{ is a path from $\U$ to $\V$}
\right\}.
\]

It remains to prove the reverse inequality. If $\delta=\infty$,
the preceding inequality implies that the infimum of the lengths
of paths joining $\U$ and $\V$ is also infinite, so the desired
equality follows. Hence assume that $\delta<\infty$. Fix $\eta>\delta$. Then there exists an $\eta$-matching $\sigma$
between $B(\U)$ and $B(\V)$. We construct a path
\[
\gamma_\eta:[0,\eta]\longrightarrow \mathcal{R}
\]
from $\U$ to $\V$, where $\mathcal{R}$ denotes the space of rectangle-decomposable persistence modules. Remove from $\sigma$ every pair in which both members are $2\eta$-trivial, and continue to denote the resulting partial matching by $\sigma$. This remains an $\eta$-matching, since every newly unmatched interval is $2\eta$-trivial. For each pair $(I,J)\in\sigma$, at least one of $I$ or $J$ is $2\eta$-significant. Proposition~\ref{prop: rect decom interpolation} therefore provides an interpolation from $\C^I$ to $\C^J$. Every interval unmatched in $\sigma$ is $2\eta$-trivial. Proposition~\ref{prop: rect decom interpolation} interpolates each unmatched $\C^I$ on the $\U$ side to $\vZero$, and interpolates from $\vZero$ to each unmatched $\C^J$ on the $\V$ side.

Taking the direct sum of all these interpolations gives a path $\gamma_\eta$ in $\mathcal{R}$ satisfying
\[
\gamma_\eta(0)\cong\U,
\qquad
\gamma_\eta(\eta)\cong\V.
\]

Fix $s,t\in[0,\eta]$ and put $h=|s-t|$. Pair the nonempty intervals that occur at both times along the same interpolation. Each paired distance is at most $h$ by Proposition~\ref{prop: rect decom interpolation}. If an interval occurs at only one of the two times, the module at the other time along its interpolation is $\vZero$, so its distance to $\vZero$ is also at most $h$. Thus, for every $\alpha>0$, the paired modules are $(h+\alpha)$-interleaved and each unmatched module is $(h+\alpha)$-interleaved with $\vZero$. This gives an $(h+\alpha)$-matching. Taking the infimum over $\alpha>0$ yields
\[
  d_B\bigl(\gamma_\eta(s),\gamma_\eta(t)\bigr)\leq |s-t|.
\]
Now let
\[
0=t_0<t_1<\ldots<t_k=\eta
\]
be any partition of $[0,\eta]$. Then
\[
\begin{aligned}
\sum_{i=1}^{k}
d_B\bigl(
\gamma_\eta(t_{i-1}),
\gamma_\eta(t_i)
\bigr)
&\leq
\sum_{i=1}^{k}(t_i-t_{i-1})=\eta.
\end{aligned}
\]
Taking the supremum over all partitions gives
\(
\len_{d_{B}}(\gamma_\eta)\leq\eta.
\)
Therefore
\[
\inf\left\{
\len_{d_{B}}(\gamma)
\;\middle|\;
\gamma \text{ is a path from $\U$ to $\V$}
\right\}
\leq \eta
\]
for every $\eta>\delta$. Taking the infimum over all $\eta>\delta$, we obtain
\[
\begin{aligned}
\inf\left\{
\len_{d_{B}}(\gamma)
\;\middle|\;
\gamma \text{ is a path from $\U$ to $\V$}
\right\}
&\leq
\inf_{\eta>\delta}\eta =\delta =d_B(\U,\V).
\end{aligned}
\]
Combining the two inequalities yields
\[
d_B(\U,\V)
=
\inf\left\{
\len_{d_{B}}(\gamma)
\;\middle|\;
\gamma \text{ is a path from $\U$ to $\V$}
\right\}.
\]
\end{proof}

\subsection{Curvature of the Space}

In this subsection, we investigate upper curvature bounds for the space of persistence modules in the sense of Alexandrov geometry; see~\cite{bridson1999metric,alexander2024alexandrov} as general references on the topic. 

A metric space $X$ has curvature bounded above by $\kappa$ in the sense of Alexandrov if it is locally $\mathrm{CAT}(\kappa)$, that is, if every point of $X$ has a $\mathrm{CAT}(\kappa)$ neighborhood with respect to the induced metric. We begin with a standard property of $\mathrm{CAT}(\kappa)$ spaces. Define
\[
D_\kappa=
\begin{cases}
\infty, & \kappa\leq 0,\\[1mm]
\displaystyle\frac{\pi}{\sqrt{\kappa}}, & \kappa>0.
\end{cases}
\]
If \(X\) is a \(\mathrm{CAT}(\kappa)\) space, then any two points \(x,y\in X\) satisfying \(d(x,y)<D_\kappa\) are joined by a unique geodesic segment; see \cite[Proposition~II.1.4(1)]{bridson1999metric}. Consequently, in a locally $\mathrm{CAT}(\kappa)$ space, every point has a neighborhood in which this geodesic uniqueness property holds.

Consider the space $\mathcal{M}^n$, defined by
\[
\mathcal{M}^n
\coloneqq
\bigl\{
U:\R^n\to\vect_K \mid d_I(U,\mathbf{0})<\infty
\bigr\}/\sim,
\qquad
U\sim V
\quad\Longleftrightarrow\quad
d_I(U,V)=0.
\]
The induced distance
\[
\tilde d_I([U],[V])\coloneqq d_I(U,V)
\]
is a well-defined metric on $\mathcal{M}^n$. In particular, it is finite-valued, since
\[
d_I(U,V)
\leq d_I(U,\mathbf{0})+d_I(\mathbf{0},V)
<\infty.
\]

Obstructions to upper Alexandrov curvature bounds are already known for spaces of persistence diagrams in the single-parameter setting; see, for the $L^2$-Wasserstein metric, Turner, Mileyko, Mukherjee, and Harer~\cite[Proposition~2.4]{review-tmmh2014}, and the discussion in~\cite[Section~5]{che_et_al2024_metric_geometry}. Here, we establish a corresponding obstruction to local upper curvature bounds in the multiparameter setting.

\begin{proposition}\label{prop:non-local-CAT}
For every $n\geq 2$, the metric space $(\mathcal{M}^n,\tilde d_I)$ is not locally $\mathrm{CAT}(\kappa)$ for any $\kappa$.
\end{proposition}

Let us first explain the idea of the proof, which is rather simple. For a fixed rectangle module $U$, we construct two distinct geodesics from $U$ to a nearby rectangle module $V_\varepsilon$. One remains within the rectangle-decomposable class, while the other has a non-rectangle-decomposable midpoint. We show that the midpoints have positive interleaving distance, so the two geodesics remain distinct in the metric quotient, which violates the $\mathrm{CAT}(\kappa)$ property described above. The particular example that we use generalizes Example \ref{ex:nonrectangle-interpolation}: whereas that example used the square $[0,6]^2$ and a shift of that rectangle by $(1,-1)$, we take $U$ to be generated by the higher-dimensional rectangle $[0,6]^n$ and $V$ to be generated by perturbing that rectangle by a small $\e > 0$ in the first two coordinates. The resulting analysis is essentially the same, but we sketch the higher-dimensional proof below.

\begin{proof}
Fixing $0<\e\leq1$, let $R=[0,6]^n$ 
and set $U=\C^R$ and $V_\e=\C^{R+\e\mathbf v}$, where $\mathbf v=(1,-1,0,\ldots,0)$. The affine rectangle
interpolation of Proposition~\ref{prop: rect decom interpolation} is
\[
  T_t=\C^{R+t\mathbf v},\qquad 0\leq t\leq\e.
\]
Then \eqref{eq:blp-rectangle-distance} gives
$d_I(T_s,T_t)=\min\{3,|s-t|\}=|s-t|$. In particular,
$d_I(U,V_\e)=\e$.

For the general interpolation, use the $\e$-interleaving induced by the
structure maps of $U$ in the nonnegative directions
$\e(\vOne-\mathbf v)$ and $\e(\vOne+\mathbf v)$, respectively.
Write $G_t$ for the interpolating family of Proposition~\ref{prop: interpolation},
reparameterized on $[0,\e]$ from $U$ to $V_\e$. This path is
$1$-Lipschitz. Since its endpoints are at distance $\e$, the triangle
inequality forces $d_I(G_s,G_t)=|s-t|$ for all $s,t$. Since $U$ has
bounded support, both families give unit-speed geodesics in $\mathcal M^n$.

To compare their midpoints, let
$\bp=(\e/2,-\e/2,3,\ldots,3)$. As in
Example~\ref{ex:nonrectangle-interpolation}, $G_{\e/2}(\bx)$ is the image
of the midpoint map
\[
  U(\bx-\e/2)\oplus V_\e(\bx-\e/2)
  \longrightarrow U(\bx+\e/2)\oplus V_\e(\bx+\e/2).
\]
Consider $\bx=\bp+\mathbf u$ with $\mathbf u\in[0,\e]^n$.
Both target summands are $K$ (the underlying field of $\vect_K$). The first two coordinates of $\bx-\e/2$
are $(u_1,u_2-\e)$, so the $U$ source is nonzero precisely when
$u_2=\e$, and the $V_\e$ source precisely when $u_1=\e$.
Each nonzero source maps diagonally into $K^2$. On this box the
midpoint module is therefore the diagonal line on the union of these
two faces, with identity maps between comparable points there, and
zero elsewhere. This recovers the obstruction to rectangle decomposability from
Example~\ref{ex:nonrectangle-interpolation}. The structure maps from
$\bp+\e\mathbf e_1$ and $\bp+\e\mathbf e_2$ (where $\mathbf{e}_i$ denotes the $i$th standard basis vector) to their coordinatewise
maximum are both nonzero, and the fiber at that maximum is one-dimensional.
In a rectangle decomposition the unique summand at that maximum would
contain both points and hence their coordinatewise minimum $\bp$,
where $G_{\e/2}(\bp)=0$.

The same missing corner distinguishes the midpoints in the metric
quotient. For $0\leq\delta<\e$, we have $G_{\e/2}(\bp+\delta)=0$, whereas
$\bp$ and $\bp+2\delta$ both lie in $R+(\e/2)\mathbf v$. A
$\delta$-interleaving would factor the identity map from $T_{\e/2}(\bp)$
to $T_{\e/2}(\bp+2\delta)$ through zero. Hence $d_I(T_{\e/2},G_{\e/2})\geq\e$.
The reverse inequality follows by passing through $U$, so the two
midpoints are exactly $\e$ apart.

Both geodesics lie in the closed $\e$-ball about the fixed point $[U]$.
If $[U]$ had a $\mathrm{CAT}(\kappa)$ neighborhood, we could choose
$\e<D_\kappa$ so small that both geodesics lie in that neighborhood.
They still minimize length there, contradicting uniqueness of the
geodesic between points at distance less than $D_\kappa$
\cite[Proposition~II.1.4(1)]{bridson1999metric}.
\end{proof}

\section{Intrinsic Interleaving Distance}\label{sec:intrinsic_interleaving}

In the previous section, we showed that the class of rectangle-decomposable persistence modules is not, in general, closed under interpolation. The alternative construction in Proposition~
\ref{prop: rect decom interpolation} provides an interpolation that stays within the class of single rectangles. In this section, we prove our main theorem, that intrinsic interleaving distance is equal to bottleneck distance on the space of rectangle-decomposable modules.

From now on, we will denote the restrictions of the bottleneck distance, the interleaving distance, and the Hausdorff distance to the space $\RR$ of rectangle-decomposable persistence modules by $d_B^{\RR}$, $d_I^{\RR}$, and $d_H^{\RR}$, respectively.

\begin{definition}[Intrinsic interleaving distance]\label{def:intrinsic-interleaving}
Let $\RR$ be the space of rectangle-decomposable persistence modules, equipped with the topology induced by $d_I$. The \emph{intrinsic interleaving distance} on $\RR$ is defined by
\[
\dI_I(U,V)
=
\inf\left\{
\ell_{d_I}(\gamma)
\;\middle|\;
\gamma:[0,1]\to\RR \text{ is continuous},
\ \gamma(0)=U,\ \gamma(1)=V
\right\},
\]
where $\ell_{d_I}$ is the path length computed using $d_I$.
\end{definition}

\subsection{Local Equivalence of Bottleneck and Hausdorff Distance}

Local metric comparisons for multiparameter persistence modules were studied by Vipond \cite[Theorem~4.1]{vipond2020}, who establishes a centered local bi-Lipschitz comparison between the interleaving distance and the matching distance on fibered barcodes for finitely presented modules. In this subsection, we establish a centered local equality between the bottleneck and Hausdorff distances. Here we use the convention $\min\emptyset=+\infty$.

\begin{proposition}\label{prop:local-db-dh}
Let
\(
\U=\bigoplus_{I\in B(\U)}\C^I
\text{ and }
\V=\bigoplus_{J\in B(\V)}\C^J
\)
be interval-decomposable persistence modules over $\R^n$. Define
\[
\e
=
\frac12
\min\left(
\left\{
d_I(\C^I,\C^{I'})
\;\middle|\;
I,I'\in B(\U),
\ d_I(\C^I,\C^{I'})>0
\right\}
\cup
\left\{
d_I(\C^I,\vZero)
\;\middle|\;
I\in B(\U),\
d_I(\C^I,\vZero)>0
\right\}
\right).
\]
If
\(
d_B(\U,\V)<\e,
\)
then
\(
d_B(\U,\V)=d_H(\U,\V).
\)
\end{proposition}

\begin{proof}
Let $ \delta=d_B(\U,\V)<\e.$ Since
\(
d_H(\U,\V)\leq d_B(\U,\V),
\) 
it is enough to prove the reverse inequality. Suppose that there exists an $\eta$-correspondence $\sigma$ between $B(\U)$ and $B(\V)$ for some $\eta<\delta.$ We will show that we can construct an $\eta'$-matching, where $\eta<\eta'< \delta$, contradicting $d_B(\U,\V)=\delta$.

For each $I\in B(\U)$, define
\[
\overline B_\eta(I)
=
\left\{
J\in B(\V)
\;\middle|\;
d_I(\C^I,\C^J)\leq\eta
\right\}.
\]
Consider the equivalence relation on $B(\U)$ given by
\[
I\sim I'
\qquad\Longleftrightarrow\qquad
d_I(\C^I,\C^{I'})=0.
\]
Let $ I_1,\ldots,I_m\in B(\U)$ be the elements, counted with multiplicity, of one such equivalence class, and suppose that $d_I(\C^{I_1},\vZero)>0$. Since the members of the class are at interleaving distance zero, $\overline B_\eta(I_1)=\overline B_\eta(I_k)$ for every $k=1,\ldots,m$.

Choose $\delta<\delta'<\e$ such that there exists a $\delta'$-matching between $B(\U)$ and $B(\V)$. Such a $\delta'$ exists by the definition of the bottleneck distance.

Since $d_I(\C^{I_k},\vZero)>0,$ the definition of $\e$ gives $d_I(\C^{I_k},\vZero)\geq 2\e>\delta'.$ Hence none of the intervals $I_1,\ldots,I_m$ can be left unmatched in the $\delta'$-matching. Thus each $I_k$ is matched to some $J_k\in B(\V)$ satisfying $d_I(\C^{I_k},\C^{J_k})\leq\delta',$ and $J_1,\ldots,J_m$ are distinct occurrences in the multiset $B(\V)$.

\smallskip
\noindent {\bf Claim 1:} $J_k\in\overline B_\eta(I_1)$ for every $k=1,\ldots,m$, hence $\left|\overline B_\eta(I_1)\right|\geq m$.
\smallskip

Consider $J_k$ in the $\eta$-correspondence $\sigma$. It cannot be left unmatched, since otherwise $d_I(\C^{J_k},\vZero)\leq\eta,$ and therefore 
\[
d_I(\C^{I_k},\vZero) \leq d_I(\C^{I_k},\C^{J_k})+d_I(\C^{J_k},\vZero)\leq \delta'+\eta <2\e,
\]
contradicting $d_I(\C^{I_k},\vZero)\geq2\e.$

Thus $J_k$ is related by $\sigma$ to some $I'\in B(\U)$ satisfying $d_I(\C^{J_k},\C^{I'})\leq\eta.$ If $d_I(\C^{I_k},\C^{I'})>0,$ then, by the definition of $\e$, 
\[
2\e \leq d_I(\C^{I_k},\C^{I'}) \leq d_I(\C^{I_k},\C^{J_k}) + d_I(\C^{J_k},\C^{I'}) \leq \delta'+\eta <2\e,
\]
which is impossible. Hence $d_I(\C^{I_k},\C^{I'})=0.$ Since $d_I(\C^{I_1},\C^{I_k})=0,$ the triangle inequality gives $d_I(\C^{I_1},\C^{I'})=0.$ Consequently, $d_I(\C^{I_1},\C^{J_k})\leq d_I(\C^{I_1},\C^{I'})+d_I(\C^{I'},\C^{J_k})\leq\eta.$ Thus $J_1,\ldots,J_m\in\overline B_\eta(I_1)$, proving the claim.

\smallskip
\noindent {\bf Claim 2:} We have $\left|\overline B_\eta(I_1)\right|\leq m$. Combining with Claim 1, we have $\left|\overline B_\eta(I_1)\right| = m$.
\smallskip

Let $J\in\overline B_\eta(I_1).$ We claim that $J$ must be matched in the $\delta'$-matching to one of $I_1,\ldots,I_m$. Indeed, $J$ cannot be left unmatched in the $\delta'$-matching, since otherwise $d_I(\C^J,\vZero)\leq\delta',$ and hence $$2\e\leq d_I(\C^{I_1},\vZero) \leq d_I(\C^{I_1},\C^J) + d_I(\C^J,\vZero) \leq \eta+\delta' <2\e,$$ contradicting $d_I(\C^{I_1},\vZero)\geq2\e$. 

Suppose, therefore, that $J$ is matched in the $\delta'$-matching to some $I'\in B(\U)$. If $d_I(\C^{I_1},\C^{I'})>0,$ then $$2\e \leq d_I(\C^{I_1},\C^{I'}) \leq d_I(\C^{I_1},\C^J) + d_I(\C^J,\C^{I'}) \leq \eta+\delta' <2\e,$$ again a contradiction. Hence $d_I(\C^{I_1},\C^{I'})=0,$ so $I'\in\{I_1,\ldots,I_m\}$. Thus, $\left|\overline B_\eta(I_1)\right|\leq m$. 

\smallskip
\noindent {\bf Claim 3:} The subsets of $B(\V)$ arising from distinct equivalence classes are disjoint.
\smallskip

Suppose $I$ and $I'$ belong to distinct equivalence classes and $J\in \overline B_\eta(I)\cap\overline B_\eta(I').$ Then  $$d_I(\C^I,\C^{I'}) \leq d_I(\C^I,\C^J) + d_I(\C^J,\C^{I'}) \leq \eta+\eta <2\e.$$ But, $d_I(\C^I,\C^{I'})>0,$ and hence the definition of $\e$ gives $d_I(\C^I,\C^{I'})\geq2\e,$ which is a contradiction. This proves the claim.
\smallskip

We can therefore construct an $\eta'$-matching, where $\eta<\eta'<\delta$. This is done in three steps:

\smallskip 
\noindent {\bf Step 1: Intervals in $B(U)$ with positive distance to $\vZero$.} Let $I_1,\ldots,I_m$ belong to the same equivalence class such that $d_{I}(C^{I_i},\vZero) > 0$ for each $i=1,\ldots,m$. We match these elements bijectively with the elements $J_1,\ldots,J_m$ of $\overline B_{\eta}(I_1)$. Since 
\[
d_I(\C^{I_i},\C^{J_i})\leq \eta<\eta', \qquad 1\leq i\leq m,
\]
the modules $\C^{I_i}$ and $\C^{J_i}$ are $\eta'$-interleaved. We perform this construction for every equivalence class in $B(\U)$ whose members have positive distance from $\vZero$. 
\smallskip

\noindent {\bf Step 2: Intervals $ I \in B(U)$ with $d_{I}(C^I,\vZero)=0$.} Suppose that $I\in B(U)$ satisfies $d_{I}(C^I,\vZero)=0$. Then $I$ may be left unmatched in an $\eta'$-matching.
\smallskip

\noindent {\bf Step 3: Unmatched intervals in $B(V)$.} Let $J\in B(\V)$ be an interval that does not appear in any $\overline B_{\eta}(I)$ with $d_I(C^I,\vZero)>0$. Consider the role of $J$ in the $\eta$-correspondence $\sigma$. If $J$ is left unmatched in $\sigma$, then $d_I(\C^J,\vZero)\leq\eta,$ so we can leave $J$ unmatched in an $\eta'$-matching. Otherwise, $J$ is related by $\sigma$ to some $I\in B(\U)$ satisfying $d_I(\C^I,\C^J)\leq\eta.$ If $ d_I(\C^I,\vZero)>0,$ then $I$ belongs to one of the equivalence classes considered above, and consequently $J\in\overline B_\eta(I).$ But every element of $\overline B_\eta(I)$ is used in the corresponding classwise bijection, contradicting the choice of $J$. Therefore $d_I(\C^I,\vZero)=0.$ It follows that $$d_I(\C^J,\vZero) \leq d_I(\C^J,\C^I) + d_I(\C^I,\vZero) \leq\eta.$$ Thus $J$ is $2\eta'$-trivial and may also be left unmatched.
\smallskip

The constructions above give an $\eta'$-matching between $B(\U)$ and $B(\V)$. This contradicts $\eta'<\delta=d_B(\U,\V).$ Hence $d_H(\U,\V)\geq\delta.$ We conclude that $d_H(\U,\V)=d_B(\U,\V).$
\end{proof}

\subsection{Intrinsic Interleaving Distance is equal to Bottleneck Distance}

Before proving the main theorem, we first establish a result for rectangle-decomposable persistence modules. A similar result was proved for geometrically convex interval-decomposable persistence modules over $\R^n$ with Lipschitz constant $2$ in~\cite[Theorem~6.2 and Remark~6.3]{ali2026hausdorff}. In the rectangle-decomposable setting, we obtain the sharper Lipschitz constant $1$.

\begin{proposition}\label{Prop: dH < dI}
    Let $\U$ and $\V$ be rectangle-decomposable persistence modules. Then $d_{H}^{\RR}(\U,\V) \leq d_{I}^{\RR}(\U,\V)$.
\end{proposition}
\begin{proof}
Let $f:\U\to \V(\e)$ and $g:\V\to \U(\e)$ be an $\e$-interleaving of $\U,\V$. By writing $f,g,\transition{2\e}{\U},\transition{2\e}{\V}$ in matrix form, we obtain the commutative diagrams 
    \[
\begin{tikzcd}
\underset{I\in B(\U)}{\bigoplus} \C^I \arrow[r] \arrow[dr] & \underset{I\in B(\U)}{\bigoplus} \C^I(2\e)\\
& \underset{J\in B(\V)}{\bigoplus} \C^J(\e) \arrow[u]
\end{tikzcd}
\quad
\begin{tikzcd}
\underset{J\in B(\V)}{\bigoplus} \C^J \arrow[r] \arrow[dr] & \underset{J\in B(\V)}{\bigoplus} \C^J(2\e)\\
& \underset{I\in B(\U)}{\bigoplus} \C^I(\e) \arrow[u]
\end{tikzcd}
\]
From the left diagram, we get 
\begin{equation}
(\transition{2\e}{\U})_{I,I'(2\e)}=\sum_{J\in  B(\V)}(g(\e))_{J(\e),I'(2\e)}\circ f_{I,J(\e)},
\end{equation}
for any pair $(I,I')\in B(\U)\times B(\U)$. It suffices to find, for every
$I\in B(\U)$, some $J\in B(\V)\cup\{\emptyset\}$ with
$d_I^{\RR}(\C^I,\C^J)\leq\e$, and likewise with $\U$ and $\V$ interchanged.

Let \(I\in B(\U)\). If \(I\) is \(2\e\)-trivial, then \(\C^I\) is \(\e\)-interleaved with \(\C^\emptyset\). Now suppose that \(I\) is \(2\e\)-significant. Taking \(I'=I\) in the above equation gives
\[
0\neq \transition{2\e}{\C^I}
=
\sum_{J\in B(\V)}
(g(\e))_{J(\e),I(2\e)}
\circ
f_{I,J(\e)}.
\]
Hence there exists some \(J\in B(\V)\) such that $(g(\e))_{J(\e),I(2\e)}\circ f_{I,J(\e)}\neq 0$. In particular, both component morphisms
\[
f_{I,J(\e)}:\C^I\longrightarrow \C^J(\e)
\qquad\text{and}\qquad
(g(\e))_{J(\e),I(2\e)}:
\C^J(\e)\longrightarrow \C^I(2\e)
\]
are nonzero. Lemma~\ref{lemma:different-type-composition} implies that \(I\) and \(J\) have the same type. Applying
Lemma~\ref{lemma: morphsism cri} to the two component morphisms shows
that corresponding finite numerical corners of $I$ and $J$ differ by
at most $\e$ in the sup norm. For bounded rectangles,
\eqref{eq:blp-rectangle-distance} now gives $d_I^{\RR}(\C^I,\C^J)\leq\e$.
For two up-sets or two down-sets, Theorem~A
of~\cite{batan_landi_pamuk2025} gives the sup norm distance between
their finite corners, so the same bound holds.

Applying the argument to the second diagram gives, for every
$J\in B(\V)$, some $I\in B(\U)\cup\{\emptyset\}$ with
$d_I^{\RR}(\C^I,\C^J)\leq\e$. Pair all nonempty intervals on opposite
sides whose modules have distance at most $\e$. Every interval left
unpaired has distance at most $\e$ to $\vZero$. Hence these pairs
form an $(\e+\alpha)$-correspondence for every $\alpha>0$.
Taking the infimum first over $\alpha>0$ and then over all interleaving
parameters $\e$ for $\U,\V$ gives
$d_H^{\RR}(\U,\V)\leq d_I^{\RR}(\U,\V)$.
\end{proof}

Now, we state the main theorem.

\begin{theorem}\label{theorem: dI^=db}
Let $\U$ and $\V$ be rectangle-decomposable persistence modules. Then
\[
\dI_{I}(\U,\V)=d_{B}^{\RR}(\U,\V).
\]
\end{theorem}
\begin{proof}

On the space of rectangle-decomposable persistence modules, the interleaving and bottleneck distances satisfy
\[
d_I^{\RR}(M,N)\leq d_B^{\RR}(M,N)\leq (2n-1)d_I^{\RR}(M,N),
\]
where the second inequality is due to Bjerkevik~\cite[Theorem~4.3]{bakke2021stability}. Hence \(d_I^{\RR}\) and \(d_B^{\RR}\) are bi-Lipschitz equivalent on the space of rectangle-decomposable modules and, in particular, induce the same topology on this space. Thus, a path is \(d_I^{\RR}\)-continuous if and only if it is \(d_B^{\RR}\)-continuous. Consequently, in the definition of the intrinsic distance associated to \(d_I^{\RR}\), the infimum may equivalently be taken over \(d_B^{\RR}\)-continuous paths. Since $d_I^{\RR}(\U,\V)\leq d_B^{\RR}(\U,\V)$ for all $\U,\V\in \RR$, we have $\dI_I(\U,\V)\leq \hat d_B^{\RR}(\U,\V)$. By Proposition~\ref{prop: db is length metric}, $d_B^{\RR}$ is a length metric, so $\hat d_B^{\RR}(\U,\V)=d_B^{\RR}(\U,\V)$. Therefore,
\[
\dI_I(\U,\V)\leq d_B^{\RR}(\U,\V).
\]

We now prove the reverse inequality. Let $\gamma:[a,b]\to \RR $ be any path from \(\U\) to \(\V\) that is continuous. For each \(t\in[a,b]\), Proposition~\ref{prop:local-db-dh} provides a neighborhood \(N_t\) of \(\gamma(t)\) such that $d_B^{\RR}(\gamma(t),W)=d_H^{\RR}(\gamma(t),W)$ for every $W\in N_t$. Since \(\gamma\) is continuous, there exists \(\delta(t)>0\) such that
\[
\gamma\bigl((t-\delta(t),t+\delta(t))\cap[a,b]\bigr)\subseteq N_t.
\]
By Cousin's lemma~\cite[Lemma~9.2]{Gordon1994}, there exists a partition
\[
a=r_0<r_1<\cdots<r_k=b,
\]
and points \(\tau_i\in[r_i,r_{i+1}], \text{ where } 0\leq i<k\), such that
\[
[r_{i},r_{i+1}]
\subset
(\tau_i-\delta(\tau_i),\tau_i+\delta(\tau_i))
\]
for every \(i\). Consequently, $\gamma([r_{i},r_{i+1}])\subseteq N_{\tau_i}$, 
and hence \(d_B^{\RR}(\gamma(\tau_{i}),\gamma(r))=d_H^{\RR}(\gamma(\tau_{i}),\gamma(r))\), where $r\in [r_{i},r_{i+1}]$. The refined partition 
\[
a=r_{0} \leq \tau_{0}\leq r_{1}\leq \tau_{1}\leq r_{2}\leq\ldots\leq r_{k-1}\leq\tau_{k-1}\leq r_{k}=b,
\] 
after omission of any repeated partition points, gives
\begin{align*}
\len_{d_{I}^{\RR}}(\gamma)
&= \sup\left\{
\sum_{i=0}^{m-1}
d_{I}^{\RR}\bigl(\gamma(t_{i}),\gamma(t_{i+1})\bigr)
\;\middle|\;
a=t_0<t_1<\ldots<t_m=b
\right\} \\
&\geq \sum_{i=0}^{k-1} \bigg(d_{I}^{\RR}\Big(\gamma(r_i),\gamma({\tau_{i}})\Big) + d_{I}^{\RR}\Big(\gamma(\tau_{i}),\gamma(r_{i+1})\Big)\bigg) \\
&\geq \sum_{i=0}^{k-1} \bigg( d_{H}^{\RR}\Big(\gamma(r_i),\gamma(\tau_{i})\Big) + d_{H}^{\RR}\Big(\gamma(\tau_{i}),\gamma(r_{i+1})\Big)\bigg)\\
&= \sum_{i=0}^{k-1} \bigg( d_{B}^{\RR}\Big(\gamma(r_i),\gamma(\tau_{i})\Big) + d_{B}^{\RR}\Big(\gamma(\tau_{i}),\gamma(r_{i+1})\Big) \bigg)\\
&\geq d_{B}^{\RR}(\U,\V).
\end{align*}
Taking the infimum over all paths $\gamma$ from $\U$ to $\V$, we obtain
\[
\dI_{I}(\U,\V)\geq d_{B}^{\RR}(\U,\V).
\]
Therefore,
\[
\dI_{I}(\U,\V)=d_{B}^{\RR}(\U,\V).
\]
\end{proof}

In Example~\ref{ex:nonrectangle-interpolation}, we saw that the interpolation construction from Proposition~\ref{prop: interpolation} does not, in general, preserve rectangle decomposability. However, this alone is not sufficient to conclude that the space of rectangle-decomposable persistence modules fails to be a length space with respect to interleaving distance. From Theorem~\ref{theorem: dI^=db}, we obtain the following corollary.

\begin{corollary}\label{cor:interleaving_not_intrinsic}
The space of rectangle-decomposable persistence modules over $\R^{n}$, where $n\geq 2$, is not a length space with respect to the interleaving distance.
\end{corollary}
\begin{proof}
For $n=2$, \cite[Example~5.1]{bakke2021stability} gives two rectangle-decomposable persistence modules $U$ and $V$ such that $d_I^{\RR}(U,V)=1$ and $d_B^{\RR}(U,V)=2$. As discussed in \cite[Section~5]{bakke2021stability}, this example generalizes to any $n>2$ by taking the product of each module with $I^{n-2}$, where $I$ is a sufficiently large interval. Thus, for every $n\geq 2$, there exist rectangle-decomposable persistence modules $U$ and $V$ over $\R^n$ such that $d_I^{\RR}(U,V)=1$ and $d_B^{\RR}(U,V)=2$. By Theorem~\ref{theorem: dI^=db}, we have
\[
\dI_I(U,V)=d_B^{\RR}(U,V)>d_I^{\RR}(U,V).
\]
Hence, the interleaving distance does not coincide with its induced intrinsic distance, and the space is not a length space.
\end{proof}

\subsection{Bottleneck Stability of Sublevel Set Persistent Homology}

Lesnick's stability theorem for multiparameter persistence~\cite[Theorem~5.3]{lesnick2015theory} states that persistent homology is stable with respect to perturbations of the underlying filtration function. More precisely, if
\[
f,g:X\longrightarrow \R^n
\]
are filtration functions on a topological space \(X\), then
\[
d_I\bigl(PH_k(f),PH_k(g)\bigr)
\leq
\norm{f-g}_{\infty}.
\]

For rectangle-decomposable persistence modules, Bjerkevik's stability theorem~\cite[Theorem~4.3]{bakke2021stability} gives
\[
d_B^{\RR}(U,V)\leq (2n-1)d_I^{\RR}(U,V).
\]
Combining these two inequalities yields
\[
d_B^{\RR}\bigl(PH_k(f),PH_k(g)\bigr)
\leq
(2n-1)\norm{f-g}_{\infty},
\]
whenever \(PH_k(f)\) and \(PH_k(g)\) are rectangle-decomposable.

This estimate applies in considerable generality, but its Lipschitz constant depends on the dimension \(n\) of the parameter space. By restricting to a suitable class of filtration functions and using Theorem~\ref{theorem: dI^=db}, we obtain the sharper dimension-independent bound
\[
d_B^{\RR}\bigl(PH_k(f),PH_k(g)\bigr)
\leq
\norm{f-g}_{\infty}.
\]

\begin{definition}[Unit-speed geodesic]
Let \(f,g:X\to\R^n\), and suppose $\e=\|f-g\|_\infty<\infty$. A family of functions
\[
\{h_t:X\to\R^n\}_{t\in[0,\varepsilon]}
\]
is called a \emph{unit-speed geodesic from \(f\) to \(g\)} with respect to the supremum metric if $h_0=f$, $h_\varepsilon=g$ and $\|h_s-h_t\|_\infty=|s-t|$ for every \(s,t\in[0,\varepsilon]\).
\end{definition}

Let $\{h_t\}_{t\in[0,\e]}$ be a unit-speed geodesic from $f$ to $g$, and define
\[
M_t\coloneqq PH_k(h_t)
\]
for every $t\in[0,\e]$. By the stability result for the interleaving distance, for all $s,t\in[0,\e]$ we have
\[
d_I(M_s,M_t) \leq \norm{h_s-h_t}_{\infty} = |s-t|.
\]
Consequently, the map
\[
\gamma\colon[0,\e]\longrightarrow \{\text{multiparameter persistence modules}\},
\]
\[
\gamma(t)=M_t,
\]
is $1$-Lipschitz with respect to the interleaving distance. In particular, $\gamma$ is continuous and determines a path from $PH_k(f)$ to $PH_k(g)$ in the space of multiparameter persistence modules.

\begin{theorem}\label{thm: stability}
Let $X$ be a topological space, and let $\mathcal{F}$ be a family of filtration functions
\[
f\colon X \longrightarrow \R^n
\]
such that the following conditions hold:
\begin{enumerate}
    \item For every $h\in\mathcal{F}$, the persistence module $PH_k(h)$ is rectangle-decomposable with finite barcode.
    \item For every $f,g\in\mathcal{F}$ at finite supremum distance, there exists a unit-speed geodesic from $f$ to $g$ in $\mathcal{F}$.
\end{enumerate}
Then, for every $f,g\in\mathcal{F}$,
\[
d_B^{\RR}\bigl(PH_k(f),PH_k(g)\bigr) \leq \norm{f-g}_{\infty}.
\]
\end{theorem}
\begin{proof}
Let $f,g\in\mathcal{F}$ and let $\e\coloneqq\norm{f-g}_{\infty}$. If $\e=\infty$, the claimed inequality is immediate. Assume now that $\e$ is finite. Then, by assumption, there exists a unit-speed geodesic
\[
\{h_t\}_{t\in[0,\e]}\subseteq\mathcal{F}
\]
from $f$ to $g$. Define
\[
M_t\coloneqq PH_k(h_t).
\]
Since every $h_t$ belongs to $\mathcal{F}$, each $M_t$ is rectangle-decomposable. Moreover, Lesnick's stability theorem gives
\[
d_I^{\RR}(M_s,M_t)
\leq
\norm{h_s-h_t}_{\infty}
=
|s-t|
\]
for every $s,t\in[0,\e]$. It follows that the $d_I$-length of the path
$\{M_t\}_{t\in[0,\e]}$ is at most $\e$. Indeed, for every partition
\[
0=t_0<t_1<\ldots<t_m=\e,
\]
we have
\[
\sum_{j=1}^{m}d_I^{\RR}(M_{t_{j-1}},M_{t_j})
\leq
\sum_{j=1}^{m}(t_j-t_{j-1})
=
\e.
\]
Therefore,
\[
\len_{d_{I}^{\RR}}\bigl(\{M_t\}_{t\in[0,\e]}\bigr)
\leq\e.
\]
By Theorem~\ref{theorem: dI^=db}, we have
\[
\begin{aligned}
d_B^{\RR}\bigl(PH_k(f),PH_k(g)\bigr)
&=
\dI_{I}(M_0,M_\e)\\
&\leq
\len_{d_{I}^{\RR}}\bigl(\{M_t\}_{t\in[0,\e]}\bigr)\\
&\leq
\e\\
&=
\norm{f-g}_{\infty}.
\end{aligned}
\]
This proves the result.
\end{proof}

Some examples of families $\mathcal{F}$ which satisfy the conditions described in the theorem are provided below.
\begin{example}
Let $\Sigma$ be a finite simplicial complex of dimension $k$, and let
\[
f:\Sigma\longrightarrow\mathbb R^2
\]
be a filtration function, meaning that $f(\tau)\leq f(\sigma)$ whenever $\tau$ is a face of $\sigma$. The subcomplexes
\[
\Sigma^f_{\bp}
=
\{\sigma\in\Sigma:f(\sigma)\leq\bp\},
\qquad \bp\in\mathbb R^2,
\]
form a bifiltration with an associated persistence chain complex
\[
\cdots\longrightarrow C_k(f)
\xrightarrow{\partial_k}
C_{k-1}(f)\longrightarrow\cdots.
\]
Since $C_{k+1}(f)=0$, we have
\[
PH_k(f)
=
\ker\!\left(
\partial_k:C_k(f)\longrightarrow C_{k-1}(f)
\right).
\]

Each simplex has a unique birth grade, so the persistence chain modules are finitely generated and free; see~\cite[Section~7.3]{botnanlesnick}. In the two-parameter setting, the kernel of a morphism between finitely generated free persistence modules is again finitely generated and free; see~\cite[Theorem~7.6 and Corollary~7.8]{botnanlesnick}. Hence $PH_k(f)$ is finitely generated and free, and therefore rectangle-decomposable.

Now let
\[
\mathcal F
=
\left\{
f:\Sigma\longrightarrow\mathbb R^2:
f \text{ is a filtration function}
\right\},
\]
equipped with the supremum metric. For any $f,g\in\mathcal F$, the linear interpolation
\[
h_t=(1-t)f+tg,\qquad t\in[0,1],
\]
lies in $\mathcal F$. If $f\neq g$, reparametrizing this path on $[0,\|f-g\|_\infty]$ gives a unit-speed geodesic in $\mathcal F$; if $f=g$, we take the constant path. Moreover, $PH_k(h_t)$ is rectangle-decomposable for every $t$.

Thus the proof of the preceding theorem applies to $\mathcal F$, yielding
\[
d_B\!\left(
PH_k(f),PH_k(g)
\right)
\leq \|f-g\|_\infty
\qquad\text{for all }f,g\in\mathcal F.
\]
\end{example}

\begin{example}\label{ex:geodesic-family}
Let $X$ be a topological space, and let
\[
f,g:X\longrightarrow\R^n
\]
be continuous functions with $\varepsilon:=\norm{f-g}_{\infty}<\infty$. If $\varepsilon>0$, the linear interpolation
\[
h_s
=
\left(1-\frac{s}{\varepsilon}\right)f
+
\frac{s}{\varepsilon}g,
\qquad s\in[0,\varepsilon],
\]
defines a unit-speed geodesic from $f$ to $g$ in $C(X,\R^n)$ equipped with the supremum metric. If $\varepsilon=0$, we take the one-point family $h_0=f=g$.

Suppose that, for some fixed $k\geq 0$, the sublevel-set persistence module $PH_k(h_s)$ is rectangle-decomposable for every $s\in[0,\varepsilon]$. Then the family
\[
\mathcal F
=
\left\{
h_s\mid s\in[0,\varepsilon]
\right\}
\]
satisfies the hypotheses of the Theorem\ref{thm: stability}. A concrete instance of this situation is given in the following example.
\end{example}

\begin{example}\label{example:staircase-geodesic}

Start with \(S^1\) and divide it into six equal arcs
\[
A_1,\ldots,A_6,
\]
ordered cyclically. We define a continuous map
\[
f:S^1\longrightarrow\mathbb R^2
\]
by sending these arcs linearly onto six consecutive axis-aligned line segments. Beginning with \(A_1\), the corresponding segments are traversed in the directions
\[
\text{right},\quad
\text{up},\quad
\text{left},\quad
\text{up},\quad
\text{left},\quad
\text{down}.
\]
The six line segments are joined consecutively at their endpoints, and the last segment returns to the starting point. Thus the image \(f(S^1)\) is a closed one-step staircase in \(\mathbb R^2\).

We keep the partition of \(S^1\) and the order of these six directions fixed, but allow the position of the staircase and the lengths of its edges to vary, subject only to the conditions that all edge lengths are positive and the curve remains closed. Let \(\mathcal F\) denote the resulting family of maps. Two examples are shown in Figure~\ref{fig:staircase-family}.

\begin{figure}[htbp]
\centering
\begin{tikzpicture}[scale=0.8, every node/.style={font=\small}]

\begin{scope}[shift={(0,0)}]

    \def\xa{0.7}
    \def\xb{1.9}
    \def\xc{4.5}
    \def\ya{0.6}
    \def\yb{1.8}
    \def\yc{3.8}

    \foreach \coord/\idx in {\xa/0,\xb/1,\xc/2}{
        \draw[densely dotted,gray]
            (\coord,0) -- (\coord,\yc);
        \node[below] at (\coord,0) {$x_{\idx}^{f}$};
    }
    \foreach \coord/\idx in {\ya/0,\yb/1,\yc/2}{
        \draw[densely dotted,gray]
            (0,\coord) -- (\xc,\coord);
        \node[left] at (0,\coord) {$y_{\idx}^{f}$};
    }

    \draw[->] (-0.15,0) -- (5,0) node[right] {$x$};
    \draw[->] (0,-0.15) -- (0,4.6) node[above] {$y$};

    \draw[very thick,blue!75!black]
        (\xa,\ya) -- (\xc,\ya) -- (\xc,\yb)
        -- (\xb,\yb) -- (\xb,\yc) -- (\xa,\yc) -- cycle;
    \node at (2.8,4.55) {$f(S^1)$};
\end{scope}

\begin{scope}[shift={(6.8,0)}]

    \def\xa{1.0}
    \def\xb{3.2}
    \def\xc{4.3}
    \def\ya{0.9}
    \def\yb{2.6}
    \def\yc{4.0}

    \foreach \coord/\idx in {\xa/0,\xb/1,\xc/2}{
        \draw[densely dotted,gray]
            (\coord,0) -- (\coord,\yc);
        \node[below] at (\coord,0) {$x_{\idx}^{g}$};
    }
    \foreach \coord/\idx in {\ya/0,\yb/1,\yc/2}{
        \draw[densely dotted,gray]
            (0,\coord) -- (\xc,\coord);
        \node[left] at (0,\coord) {$y_{\idx}^{g}$};
    }

    \draw[->] (-0.15,0) -- (5,0) node[right] {$x$};
    \draw[->] (0,-0.15) -- (0,4.6) node[above] {$y$};

    \draw[very thick,red!75!black]
        (\xa,\ya) -- (\xc,\ya) -- (\xc,\yb)
        -- (\xb,\yb) -- (\xb,\yc) -- (\xa,\yc) -- cycle;
    \node at (2.8,4.55) {$g(S^1)$};
\end{scope}

\begin{scope}[shift={(13.6,0)}]

    \draw[->] (-0.15,0) -- (5,0) node[right] {$x$};
    \draw[->] (0,-0.15) -- (0,4.6) node[above] {$y$};

    \foreach \lam in {0.2,0.4,0.6,0.8}{
        \pgfmathsetmacro{\xA}{(1-\lam)*0.7 + \lam*1.0}
        \pgfmathsetmacro{\xB}{(1-\lam)*1.9 + \lam*3.2}
        \pgfmathsetmacro{\xC}{(1-\lam)*4.5 + \lam*4.3}
        \pgfmathsetmacro{\yA}{(1-\lam)*0.6 + \lam*0.9}
        \pgfmathsetmacro{\yB}{(1-\lam)*1.8 + \lam*2.6}
        \pgfmathsetmacro{\yC}{(1-\lam)*3.8 + \lam*4.0}

        \draw[thick,gray!70]
            (\xA,\yA) -- (\xC,\yA) -- (\xC,\yB)
            -- (\xB,\yB) -- (\xB,\yC) -- (\xA,\yC) -- cycle;
    }

    \draw[very thick,blue!75!black]
        (0.7,0.6) -- (4.5,0.6) -- (4.5,1.8)
        -- (1.9,1.8) -- (1.9,3.8) -- (0.7,3.8) -- cycle;

    \draw[very thick,red!75!black]
        (1.0,0.9) -- (4.3,0.9) -- (4.3,2.6)
        -- (3.2,2.6) -- (3.2,4.0) -- (1.0,4.0) -- cycle;
\end{scope}

\end{tikzpicture}
\caption{Two maps \(f,g\in\mathcal F\) and the unit-speed geodesic between them.}
\label{fig:staircase-family}
\end{figure}
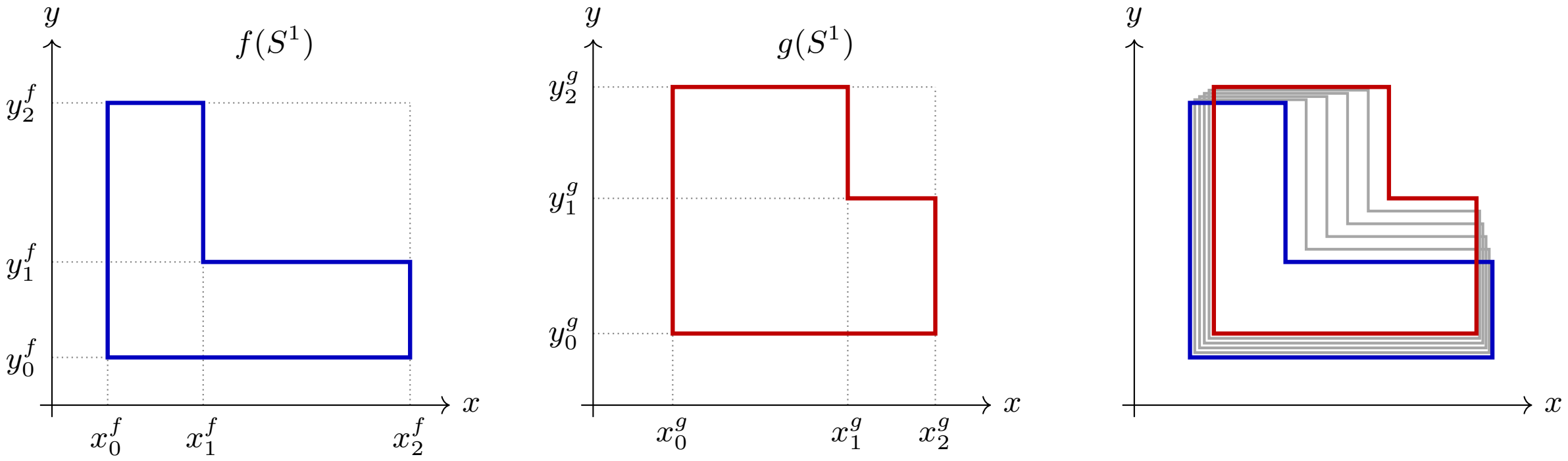

For a map \(q\in\mathcal F\), denote its coordinate levels by
\[
x_0^q<x_1^q<x_2^q,
\qquad
y_0^q<y_1^q<y_2^q.
\]
We take homology over a fixed field \(K\) and consider
\[
X_u^q
=
q^{-1}\bigl((-\infty,a]\times(-\infty,b]\bigr),
\qquad
PH_0(q)(u)=H_0(X_u^q;K),
\quad u=(a,b).
\]
The rectangle decomposition is
\[
PH_0(q)
\cong
\C^{R_0^q}\oplus\C^{R_1^q},
\]
where
\[
\begin{aligned}
R_0^q
&=[x_0^q,\infty)\times[y_0^q,\infty),\\
R_1^q
&=[x_1^q,x_2^q)\times[y_1^q,y_2^q).
\end{aligned}
\]
Here \(\C^R\) denotes the interval module supported on \(R\).

To verify the decomposition, let \(z_0,z_1\in S^1\) map to the
southwest vertex \((x_0^q,y_0^q)\) and the inward corner
\((x_1^q,y_1^q)\), respectively. The sublevel set is empty outside
\(R_0^q\). Every nonempty sublevel set contains \(z_0\), and any
additional component must contain \(z_1\).

Once \(z_1\) is present, it connects to \(z_0\) through the right
and bottom edges precisely when \(a\geq x_2^q\), or through the
top and left edges precisely when \(b\geq y_2^q\).
Thus the two points belong to distinct components exactly on
\(R_1^q\). The class \([z_0]\) persists throughout \(R_0^q\),
while the difference \([z_1]-[z_0]\) is preserved within \(R_1^q\)
and maps to zero when the components merge. These classes give
compatible bases exhibiting the claimed decomposition.
Hence every map in \(\mathcal F\) has rectangle-decomposable
degree-zero persistence.

Finally, take any two distinct maps \(f,g\in\mathcal F\).
Equip the function spaces with the supremum metric induced by
the maximum norm on \(\mathbb R^2\), and write
\[
f_i=f|_{A_i},
\qquad
g_i=g|_{A_i},
\qquad
\delta_i=\|f_i-g_i\|_\infty.
\]
Since the arcs cover \(S^1\),
\[
\varepsilon:=\|f-g\|_\infty
=
\sup_{z\in S^1}\|f(z)-g(z)\|_\infty
=
\max_{1\leq i\leq6}\delta_i>0.
\]

For each \(i\) with \(\delta_i>0\), the corresponding segment maps
are joined by the geodesic
\[
\gamma_i(r)
=
\left(1-\frac{r}{\delta_i}\right)f_i
+
\frac{r}{\delta_i}g_i,
\qquad r\in[0,\delta_i],
\]
because
\[
\|\gamma_i(r)-\gamma_i(r')\|_\infty=|r-r'|.
\]
When \(\delta_i=0\), set \(\gamma_i(r)=f_i=g_i\).

To combine these paths, reparameterize them on the common interval
\([0,\varepsilon]\) and define
\[
h_s|_{A_i}
=
\gamma_i\!\left(\frac{\delta_i}{\varepsilon}s\right)
=
\left(1-\frac{s}{\varepsilon}\right)f_i
+
\frac{s}{\varepsilon}g_i, \qquad \text{where } s \in [0,\e].
\]
The same interpolation coefficient is used on every arc, so
adjacent segment maps agree at their shared endpoints.
They therefore glue to a continuous map
\(h_s:S^1\to\mathbb R^2\), with \(h_0=f\) and
\(h_\varepsilon=g\).

For all \(s,t\in[0,\varepsilon]\),
\[
\begin{aligned}
\|h_s-h_t\|_\infty
&=
\max_{1\leq i\leq6}
\bigl\|h_s|_{A_i}-h_t|_{A_i}\bigr\|_\infty\\
&=
\max_{1\leq i\leq6}
\frac{\delta_i}{\varepsilon}|s-t|\\
&=
\frac{|s-t|}{\varepsilon}
\max_{1\leq i\leq6}\delta_i\\
&=
\frac{|s-t|}{\varepsilon}\,\varepsilon\\
&=
|s-t|.
\end{aligned}
\]
Hence the path \(s\mapsto h_s\) is a unit-speed geodesic from \(f\) to \(g\).

Moreover, the coordinate levels of \(h_s\) are convex combinations
of the corresponding levels of \(f\) and \(g\), so their strict
order is preserved. Each \(h_s\) is therefore again a one-step
staircase in \(\mathcal F\). Consequently, this geodesic stays
within \(\mathcal F\), and every intermediate module
\(PH_0(h_s)\) is rectangle-decomposable.
When \(f=g\), we simply take the constant path.
\end{example}
\begin{remark}
The choice of a single staircase is important in the preceding example. If one considers a shape with two consecutive staircase turns, then the support of one of the resulting \(H_0\)-classes is no longer a rectangle in the parameter plane. Instead, the class persists over a staircase-shaped region, so the corresponding interval module is not a rectangle interval. Hence the associated two-parameter persistence module need not be rectangle-decomposable.
\end{remark}

\section*{Funding}

Needham was partially supported by NSF grants  DMS--2324962 and CIF--2526630. 

\section*{AI Declaration}

The authors clarify their use of AI tools in the preparation of this article as follows. The main results were conceptualized and initially proved by the authors. AI tools were used to revise the document and check for errors. In particular, a gap in the first version of the proof of Theorem~\ref{theorem: dI^=db} was found during one of these reviews, where it was suggested that Cousin's lemma could be used to fix it. Other small errors, refinements, and missing connections to the literature were also caught in AI review. The authors take full responsibility for the content of the final manuscript. 

\bibliography{bibliography_arxiv}

\end{document}